\documentclass[12pt]{article}
\usepackage[margin=1in, headheight=14.5pt]{geometry}
\usepackage{graphicx} 
\usepackage{float}
\usepackage{hyperref}
\usepackage{ytableau}
\usepackage{amsmath, amssymb, amsthm}

\usepackage{mathtools}
\usepackage{dirtytalk}
\usepackage{enumitem}
\usepackage{bbm, mathabx}
\usepackage{mathrsfs} 
\usepackage{tikz}
\usepackage{fancyhdr}
\usepackage{makecell}
\allowdisplaybreaks
\usepackage[doi=false,isbn=false,url=false,clearlang=true,maxbibnames=99]{biblatex} 
\renewbibmacro{in:}{\ifentrytype{article}{}{\printtext{\bibstring{in}\intitlepunct}}}
\AtEveryBibitem{\clearlist{language}}
\AtBeginBibliography{\emergencystretch=0.5em}

\newcommand{\subjclass}[2][2020]{%
  \AddToHookNext{cmd/maketitle/after}{%
    \begingroup
    \renewcommand{\thefootnote}{}%
    \footnotetext[0]{#1 \textit{Mathematics Subject Classification.}
      \enspace #2.}%
    \endgroup
  }%
}

\usepackage[colorinlistoftodos]{todonotes}
\numberwithin{equation}{section}
\newtheorem{thm}[equation]{Theorem}
\newtheorem{cor}[equation]{Corollary}
\newtheorem{prop}[equation]{Proposition}
\newtheorem{lem}[equation]{Lemma}
\theoremstyle{definition}
\newtheorem{defn}[equation]{Definition}
\newtheorem{const}[equation]{Construction}
\newtheorem{eg}[equation]{Example}
\newtheorem{rem}[equation]{Remark}
\newtheorem{conj}[equation]{Conjecture}

\newcommand{\forestpoly}{\mathfrak{P}}

\newcommand{\ZZ}{\mathbb{Z}}
\newcommand{\CC}{\mathbb{C}}
\newcommand{\FF}{\mathbb{F}}
\newcommand{\Pet}
{\operatorname{Pet}}

\newcommand{\PetSch}{\operatorname{Pet}}

\newcommand{\Poin}{\operatorname{Poin}}

\newcommand{\Perm}{\operatorname{Perm}}
\newcommand{\hessSch}{\mathcal{H}ess}

\newcommand{\hess}{\mathcal{H}ess}
\newcommand{\fl}[1][n]{\mathcal{F}\ell_{#1}}

\newcommand{\tautlb}{\mathcal{L}}

\newcommand{\weightlb}{\mathcal{L}}
\newcommand{\for}[1][n]{\mathtt{For}_{#1}}
\newcommand{\tree}[1][n]{\mathtt{Tree}_{#1}}
\newcommand{\DS}[1][1, n]{\operatorname{DS}_{#1}}

\newcommand{\lsupp}{\operatorname{LSupp}}
\newcommand{\IN}{\operatorname{Int}}
\newcommand{\Schub}{\mathfrak{S}}
\newcommand{\OmegaPark}[1][m]{\mathrm{\Omega Park}_{#1}}

\renewcommand\vec{\mathbf}

\title{Components of subregular $\Delta$-Hessenberg varieties}
\author{Lucas Gagnon, Alexander Woo, Zijing Zhuang}
\date{\today}

\begin{document}

\maketitle

\begin{abstract}
    In a series of papers, Nadeau and Tewari provide a remarkable formula for the Schubert expansion of the class of the permutahedral variety in the cohomology of the flag variety. 
    Their result extends to any Hessenberg variety for the minimal indecomposable coideal over a regular linear operator.  
    We study the analogous problem for Hessenberg varieties with the same coideal over any subregular operator, which are non-reduced, reducible schemes.  
    We (1) prove these schemes have the same class as the permutahedral variety, (2) classify their irreducible components, and (3) refine the Nadeau--Tewari formula for the class of each component.  
\end{abstract}

\section{Introduction}
Given any subscheme $X$ of the complete flag variety $\fl$, the Poincar\'{e} dual class $[X]$ expands with nonnegative coefficients into the basis of Schubert classes.  
When $X$ is an interesting subscheme, finding a combinatorial description for these coefficients is a challenging and important problem.  
For example, the Schubert coefficients for Richardson varieties are the generalized Littlewood-Richardson coefficients, 
while partial solutions for Springer fibers~\cite{DCKSpringerBasis, SpinkTewariSpringer}, torus orbit closures~\cite{BergetFink}, and closures of orbits of spherical subgroups~\cite{Brion} reveal interesting combinatorial phenomena.

In~\cite{NT}, Nadeau and Tewari solve the Schubert expansion problem for the permutahedral variety $\Perm_{n} \subseteq \fl$.  
The permutahedral variety is an example of what we will call a \emph{$\Delta$-Hessenberg variety}, denoted as $\hessSch(L;\Delta)$;  the $\Delta$-Hessenberg varieties are a family of subschemes of $\fl$ determined by the choice of a linear operator $L$ and the \emph{minimal indecomposable coideal} $\Delta := \{(i, i+1) \;|\; 1 \le i < n\}$. The permutahedral variety is the $\Delta$-Hessenberg variety for any regular semisimple $L$, while taking $L$ to be regular and nilpotent produces the well-known  \emph{Peterson variety}. In fact, fixing $\Delta$ and varying $L$ over all regular operators gives a flat family~\cite{brosnan2018unit}, so Nadeau and Tewari's result actually solves the Schubert problem for every $\hessSch(L;\Delta)$ such that $L$ is regular, including the Peterson variety.

In this paper, we consider \emph{subregular $\Delta$-Hessenberg varieties}.  These are Hessenberg varieties for the coideal $\Delta$ and any subregular operator $L$.  
We warn the reader that, despite the terminology, subregular $\Delta$-Hessenberg varieties are schemes that are neither reduced nor irreducible.  
Our first main result shows that subregular $\Delta$-Hessenberg varieties belong to the flat family containing $\Perm_{n}$ and $\PetSch_{n}$. 
A much wider characterization of flat families of Hessenberg varieties, which generalizes our finding, has recently been proved by other methods by Harada, Precup, and Robichaux~\cite{harada2026dimensionstypeahessenberg}.  

To state our result, recall that the relevant properties of subregular $\Delta$-Hessenberg varieties are determined by the algebraic multiplicities of the eigenvalues of the operator $L$, which we write as $(b_{1}, \ldots, b_{m}, b_{m+1}+1)$, with $b_{m+1}+1$ corresponding to the repeated eigenvalue.  

\begin{thm}[Equivalent to Theorem \ref{thm:subregular_case_Poin}]
\label{thm:introthm1}
If $L$ is subregular then $\hess(L; \Delta)$ is equidimensional of dimension $n-1$ with $\big(b_{m+1} \times \prod_{i=1}^{m} (b_{i}+1) \big)$-many components.
\end{thm}

Our proof uses a new recursion on Poincaré polynomials for regular and subregular $\Delta$-Hessenberg varieties,  Theorem~\ref{thm:CombinatorialPoincare}. Tymoczko~\cite{tymoczko2006linear} and Precup~\cite{Precup} give combinatorial formulas for these polynomials; in most cases it is difficult to compare their formulas and our recursion and~\cite{tymoczko2006linear} does not immediately imply Theorem~\ref{thm:introthm1}; see Section~\ref{sec:TymoczkoComparison}. 

In Theorem~\ref{thm:components_are_components} we show that for each subregular $L$, the irreducible components of $\hess(L; \Delta)$ correspond naturally to the $L$-invariant subspaces $U \subseteq \mathbb{C}^{n}$ for which $L|_{U}$ is also subregular.  
We bijectively index these subspaces by elements of
\[
\mathcal{A} = 
[0, b_{1}]
\times 
[0, b_{2}]
\times
\cdots
\times
[0, b_{m}]
\times
[1, b_{m+1}],
\qquad\text{where $[r, s] = \{r, r+1, \ldots, s\}$,}
\]
which give the algebraic multiplicities of the eigenvalues of $L|_{U}$.  
Going forward we write $C_{A}$ for the component indexed by $A \in \mathcal{A}$.

\begin{thm} 
\label{thm:into_components}
For $A = (a_{1}, \ldots, a_{m+1}) \in \mathcal{A}$, the class of $C_{A}$ depends only on $|A| = \sum a_{i}$.
\end{thm}

Theorems~\ref{thm:introthm1} and~\ref{thm:into_components} suggest the question: how do the irreducible components of a subregular $\Delta$-Hessenberg variety interact with Nadeau and Tewari's formula?  
To give more detail, we first describe the combinatorial engine of~\cite{NT}, the \emph{$\Omega$-parking procedure}.  
Given $m$ ordered cars with parking preferences $(v_{1}, \ldots, v_{m}) \in \ZZ^{m}$, this procedure assigns each car a unique spot in $\ZZ$. 
A word is said to \emph{successfully $\Omega$-park} if the $m$ cars are bijectively assigned the spots $1, \ldots, m$.  
Then~\cite[Theorem 1.1]{NT} states that 
\begin{equation}
\label{eq:intro_nt_theorem}
[\Perm_n]=\sum_{\substack{ w \in S_{n} \\  \ell(w)=n-1 }} a_w[X^w],
\end{equation}
where $a_{w}$ is the number of reduced words $v$ for $w^{-1}$ that, taken as parking preferences,  $\Omega$-park successfully.  

We show that the classes of the components can also be described by $\Omega$-parking.  For $k = 1, \ldots, n-1$, let $a_{w,k}$ be the number of reduced words of $w^{-1}$ that $\Omega$-park successfully in such a way that the first $k-1$ cars are placed in the first $k-1$ spots (in any order), the next $n-k-1$ cars are placed in spots $k+1, \ldots, n-1$ (in any order), and the last car in the $k$th spot.

\begin{thm}[Theorem \ref{thm:components_to_Schuberts}]
For any $A\in\mathcal{A}$ with $|A|=k$,
$\displaystyle
[C_{A}] = \sum_{\substack{w \in S_{n} \\ \ell(w) = n-1}} a_{w, k} [X^{w}].
$
\end{thm}

Astute readers may notice that $a_{w} \neq \sum_{k=1}^{n-1} a_{w, k}$, reflecting the number of components with $|A| = k$ \textit{and} the nontrivial scheme-theoretic multiplicity of each component in $\hessSch(L; \Delta)$.  

\begin{cor}[Corollaries~\ref{cor:compnent_multiplicity} and~\ref{cor:geometric_multiplicity}]
If $m_{A}$ is the multiplicity of $\hess(L; \Delta)$ along $C_{A}$, then
\[
\sum_{A \in \mathcal{A} \;:\; |A| = k} m_{A} = \binom{n-2}{k-1}.
\]
If $L$ is semisimple then each $m_{A} = 1$. If $L$ is nilpotent then $\mathcal{A} = \{(k)\mid 1\leq k\leq n-1\}$ and $m_{(k)} = \binom{n-2}{k-1}$.
\end{cor}

In Conjecture~\ref{conj:multiplicity} we suggest a complete, empirically tested formula for each $m_{A}$.

The remainder of the introduction will discuss our proof and initial motivation.  
The essential tool in Nadeau–Tewari's proof of their formula is a basis $\forestpoly_{F}$ of the polynomial ring $\ZZ[x_{1}, \ldots, x_{n}]$ whose elements are known as \emph{forest polynomials}.  The indexing object $F$ for $\forestpoly_{F}$ is an \emph{indexed forest}, which is a planar embedding of a sequence of plane binary trees, for example
\[
F
=
\begin{tikzpicture}[scale = 0.8, baseline = 0.8*0.1cm]
\foreach \x in {1, 2, 3, 4, 5, 6, 7, 8, 9, 10}{
    \draw[fill] (\x, 0) circle (2pt) node (l\x) {};
    }
\draw[fill] (2.5, 0.5) circle (2pt) node (i2) {};
\draw[fill] (2, 1) circle (2pt) node (i1) {};
\draw[fill] (5.5, 0.5) circle (2pt) node (i4) {};
\draw[fill] (8.5, 0.5) circle (2pt) node (i6) {};
\draw[fill] (8, 1) circle (2pt) node (i5) {};
\draw[fill] (8.5, 1.5) circle (2pt) node (i7) {};
\foreach \s/\t in {l2/i2, l3/i2, l1/i1, i2/i1, l5/i4, l6/i4, l8/i6, l9/i6, l7/i5, i5/i6, l10/i7, i7/i5}{
    \draw (\s.center) -- (\t.center);
    }
\end{tikzpicture}.
\]
Let $\tree[n]$ be the set of indexed forests that are (left-justified) trees with $n$ leaves.  
Then~\cite[Proof of Theorem 5.11]{NT} shows that, under the Poincar\'e pairing, 
\[
\langle [\Perm_n], \mathfrak{P}_{F} \rangle
=
\begin{cases}
\#\{\text{linear extensions of $F$}\} & \text{if $F \in \tree[n]$,} \\
0 & \text{otherwise,}
\end{cases}
\]
where `linear extensions of $F$' means linear extensions of the poset with Hasse diagram $F \setminus \{\text{leaves}\}$.  
By expanding each Schubert polynomial---representing the dual of a Schubert class---as a sum of forest polynomials,~\cite[Theorem 1.4]{NT} establishes the $\Omega$-parking formula.    

To state our refinement, note that every $F \in \tree[n]$ has a left and right subtree, $F_{L}$ and $F_{R}$.  
Let $\tree[k, n]$ denote the set of all $F \in \tree[n]$ for which $F_{L}$ has $k$ leaves.  

\begin{thm}[Theorem \ref{thm:componentforestproduct}]
For $F \in \tree[n]$ and $A\in\mathcal{A}$ with $|A|=k$, 
\[
\langle [C_{A}], \mathfrak{P}_{F} \rangle
=
\begin{cases}
\#\{\text{linear extensions of $F_{L}$}\}
\;\#\{\text{linear extensions of $F_{R}$}\}
& \text{if $F \in \tree[k, n]$,} \\
0 & \text{otherwise.}
\end{cases}
\]
\end{thm}

Nadeau--Spink--Tewari~\cite{nadeau2024geometryquasisymmetriccoinvariants} and Bergeron--Gagnon--Nadeau--Spink--Tewari~\cite{BGNST2025QFL} interpret the $\Omega$-parking formula as a byproduct of the so-called ``HHMP degeneration'' of $\Perm_{n}$ into Richardson varieties~\cite{AndersonTymoczko, HHMP, lian2024hhmp}.  
Combinatorially, this degeneration corresponds to the recursive partition of $\tree[n]$ according to the lowest internal nodes, \emph{i.e.} ``bottom up.''  
Our approach is the first step in a distinct but compatible ``top down'' decomposition.  
Nonetheless, getting to $\Omega$-parking from either decomposition requires a conceptual leap.

The paper is organized as follows: In Section~\ref{section:preliminaries}, we review the background on flag varieties and Hessenberg varieties, including linear operators. 
In Section~\ref{SSec31} we prove Theorem~\ref{thm:subregular_case_Poin} by a recursion for the Poincar\'{e} polynomial of $\hess(L; \Delta)$; we also compute the full polynomial in special cases.   
In Section~\ref{SSec32}, we construct each component of $\hess(L; \Delta)$ via Theorem~\ref{thm:components_are_components} and prove Theorem~\ref{thm:componentclass}, determining a polynomial representative for each component class.  
In Section~\ref{section:forest_result}, we compute the Poincar\'e pairing of forest polynomials  with component classes to determine their Schubert expansion. 
Finally, Section~\ref{sec:5} refines the Nadeau--Tewari formula to describe the Schubert expansion of the classes of the components.

\textbf{Acknowledgment:}  This work was begun while the second author was a sabbatical visitor at the Department of Mathematics of Washington University in St. Louis.  He thanks the department for its hospitality.  The third author is partially supported by NSF 2237057 and is also grateful to her advisor, Martha Precup, for introducing these topics.  The authors used ChatGPT to develop the proof of Lemma~\ref{lem:2EulRecurrence} and to help with final editing for usage and grammar.

\section{Preliminaries}
\label{section:preliminaries}
This section recalls preliminary facts about Schubert calculus and Hessenberg varieties.  

\paragraph{Conventions:} With the exception of Sections~\ref{section:HessPrelims} and~\ref{section:poincare} we exclusively work over $\mathbb{C}$, but the interested reader can verify that everything in this paper holds over an arbitrary field so long as an appropriate substitute is used for cohomology.

Given a scheme $X$, the \emph{Poincaré polynomial} of $X$ is
\[
\Poin(X;t) \coloneq \sum_j \operatorname{rank}\left(H^j(X)\right) t^j \in \ZZ[t].
\]
By an \emph{(irreducible) component} of $X$ we mean the variety of closed points that makes up the component.  In other words, a component is the induced reduced scheme.

Fix, once and for all, a positive integer $n$, and let $\vec{e}_{i}$ denote the $i$th standard basis vector of $\mathbb{C}^{n}$.  
Let $S_{n}$ denote the symmetric group on $\{1, \ldots, n\}$, and let $S_{(\infty)} = \bigcup_{n \ge 1} S_{n}$, which is generated by the set of all simple transpositions $s_{k}$ swapping $k$ and $k+1$.  The group $S_{(\infty)}$ acts on polynomials in $\mathbb{Z}[x_{1}, x_{2}, \ldots]$ by permuting variables, so that $wx_{k} = x_{w(k)}$.

\subsection{Flag Varieties and Schubert calculus}

Let $B \subseteq \mathrm{GL}_{n}$ be the subgroup of upper triangular matrices.  
The \emph{flag variety} is the coset space $\fl = \mathrm{GL}_{n}/B$, which is a smooth projective variety of dimension $\binom{n}{2}$.  
We identify $\fl$ with the space of complete flags
\[
F_{\bullet}=\left(\{0\} \subset F_1 \subset \cdots \subset F_n = \mathbb{C}^n\right)
\qquad
\text{with $\dim(F_{i})=i$}
\]
by associating $hB \in \mathrm{GL}_{n}/B$ with the flag for which $F_{i} = \langle h\vec{e}_{1}, h\vec{e}_{2}, \ldots, h\vec{e}_{i} \rangle$.  
Note $G$ acts on $G/B$ by left multiplication; on flags this is the action coming from the action of $G$ on $\mathbb{C}^n$.
In this section, we recall some important details about the flag variety and its cohomology ring, referring the  interested reader to \cite{fulton1997young} and \cite{billey2025introduction} for a more detailed account.  

Given any $\omega=a_1\vec{e}_1+\cdots+a_n\vec{e}_n \in \mathbb{Z}^{n}$,
the \emph{line bundle of weight $\omega$} is the quotient $\weightlb_\omega=G\times_B\mathbb{C}_\omega$ of $G\times\mathbb{C}$ by the $B$-action $b\cdot(g,v)=(gb^{-1},b_{11}^{a_1}b_{22}^{a_2}\cdots b_{nn}^{a_n} v)$, where $b_{ii}$ is the $i$th diagonal entry of $b$. 
We can present the cohomology ring of $\fl$ using the Chern classes $x_i=-c_1(\tautlb_{\vec{e}_{i}})$.  
Let $I_n^{+}$ be the ideal of the polynomial ring $\mathbb{Z}\left[x_1, x_2, \ldots, x_n\right]$ generated by all homogeneous symmetric polynomials of positive degree.
 
\begin{thm}[Borel Presentation]
The cohomology ring of the flag variety is
$$
H^{*}(\fl, \mathbb{Z}) 
= \mathbb{Z}\left[x_1, x_2, \ldots, x_n\right] / I_n^{+}.
$$
\end{thm}

We next recall the definition of a Schubert variety.  
Given $w \in S_{n}$ and a flag $E_{\bullet}$ associated to $hB \in \mathrm{GL}_{n}/B$, the \emph{Schubert cell $X_\circ^w(E_\bullet)$ with respect to $E_\bullet$} and the \textit{Schubert variety $X^w(E_\bullet)$ with respect to $E_\bullet$} are, respectively,
\[
X_\circ^w(E_\bullet) = hBwB/B
\qquad\text{and}\qquad
X^w(E_\bullet) = \overline{X_\circ^w(E_\bullet)}.
\]
We will also need Fulton's essential set definition of Schubert varieties.  
For $w \in S_{n}$, define the \emph{rank function} $r_w: [n]\times [n] \rightarrow \{0,\ldots,n\}$ by $r_w(i,j)=\#\{k\in[j]\mid w(k)\leq i\}$ and the \emph{essential set} $\mathrm{Ess}(w)=\{(i,j)\in[n]\times[n]\mid w^{-1}(i)\leq j<w^{-1}(i+1), w(j)\leq i<w(j+1)\}$. 

\begin{prop}[{\cite{fulton1992flags}}]
    For any flag $E_\bullet$ and any $w\in S_n$,
$$X^w\left(E_{\bullet}\right)=\left\{F_{\bullet} \in \fl \mid \operatorname{dim}\left(E_i \cap F_j\right) \geq r_w(i,j) \text { for all } (i,j)\in \mathrm{Ess}(w)\right\}.$$
\end{prop}

The dimension of a Schubert variety is
\[
\dim(X^w(E_{\bullet})) =\ell(w)
\qquad\text{where}\qquad
\ell(w) = |\{(i,j)\mid i<j, w(i)>w(j)\}|.
\]
This means the codimension of $X^w(E_{\bullet})$ inside $\fl[n]$ is $\binom{n}{2}-\ell(w)$.  
In later sections we will also use the fact that Schubert varieties are Cohen--Macaulay \cite{ramanathan1985schubert}.  

Let $E^{std}_\bullet$ be the standard coordinate flag defined by $E^{std}_i=\langle \vec{e}_1,\ldots,\vec{e}_i\rangle$, and abbreviate
\[
X_\circ^w \coloneq X_\circ^w(E^{std}_\bullet)
\qquad\text{and}\qquad
X^w  \coloneq X^w(E^{std}_\bullet).
\]
Notice that because $X^w(E_\bullet)=hX^w$, we have an equality of Poincar\'{e} dual cohomology classes $[X^w(E_\bullet)]=[X^w]$ for any $E_\bullet$.

We now define Schubert polynomials.  
Recall that for $i \in \{1, \ldots, n-1\}$ the \emph{$i$th divided difference operator} is
\[
\partial_i(f)=\frac{f-s_if}{x_i-x_{i+1}}
\qquad\text{for $f \in \mathbb{Z}[x_1,x_2\ldots,x_n]$}.
\]
For $w_{0} = n\cdots 2 1$, the longest element in $S_{n}$, we define $\Schub_{w_0}=x_1^{n-1}x_2^{n-2}\cdots x_{n-1}$.  
For other $w \in S_{n}$,  the Schubert polynomial $\Schub_{w}$ is recursively defined by
\[
\Schub_{ws_i}=\partial_i(\Schub_w)
\qquad\text{if $w(i) > w(i+1)$}.
\]
It is easy to see that $(\partial_i)^2=0$ and $\partial_i \partial_{i+1} \partial_i=\partial_{i+1} \partial_i \partial_{i+1}$, so $\Schub_w$ is well-defined for any $w$.

\begin{thm}
Under the Borel presentation, $[X^w]=\Schub_{w_0w}(x_{1}, x_{2}, \ldots, x_{n}) \in H^*(\fl)$.
\end{thm}

We now recall Monk's rule.  
For $1\le k < n-1$, 
\[
[X^{w_0s_k}]=\Schub_{s_k}=(x_1+\cdots+x_k)\in H^*(\fl).
\]
Then for any $w\in S_n$, if we write $t_{i, j}$ for the transposition of $i$ and $j$,
\[
[X^{w_0s_k}][X^w]=\sum_{\substack{v=wt_{ij}, \\ \ell(v)=\ell(w)-1, \\ i\leq k<j}} [X^v].
\]

Given polynomial representatives $f$ and $g$ of respective degrees $d$ and $\binom{n}{2}-d$, the Poincar\'e pairing is
\[
\langle f, g \rangle
= 
\sum_{w \in S_{n}} w \left( \frac{fg}{\prod_{1 \le i < j \le n} \left( x_{i} - x_{j} \right) } \right).
\]
Under this pairing, $[X^w]$ is dual to $[X^{w_0w}]$, so
$$
\langle \Schub_{w_0w}, \Schub_{w_0v}\rangle = 
\langle \Schub_{w_0w}, [X^v] \rangle = 
\langle [X^w], [X^v]\rangle = \begin{cases} 1 & v=w_0w \\0 & \mathrm{otherwise} \end{cases}.
$$
In particular, for any class
$f\in H^*(\fl)$ we have $f=\sum_{w\in S_n} \langle f,\Schub_w\rangle [X^w]$.

\subsection{Recollection on Linear Operators}
\label{sec:JordanTerms}

We recall some relevant facts about Jordan canonical form.  
For $\gamma \in \mathbb{C}$ and $b \in \mathbb{Z}_{\ge 1}$, the corresponding \emph{Jordan block matrix} is 
\[
J_{b}(\gamma) = 
\begin{bsmallmatrix}
1 & \gamma & 0 & \cdots & 0 & 0 \\
0 & 1 & \gamma & \cdots & 0 & 0 \\
0 & 0 & 1 & \cdots & 0 & 0 \\
\vdots & \vdots & \vdots & \ddots & \vdots & \vdots \\
0 & 0 & 0 & \cdots & 1 & \gamma \\
0 & 0 & 0 & \cdots & 0 & 1
\end{bsmallmatrix}
\in \mathrm{Mat}_{b}(\mathbb{C}).
\]
Every linear operator $X$ can be represented by a matrix in \emph{Jordan canonical form}
\[
J_{b_{1}}(\gamma_{1}) \oplus J_{b_{2}}(\gamma_{2}) \oplus \cdots \oplus J_{b_{k}}(\gamma_{k}) 
=
\left[\!\!\begin{array}{c|c|c|c}
J_{b_{1}}(\gamma_{1}) & 0 & \cdots & 0 \\\hline
0 & J_{b_{2}}(\gamma_{2}) & \cdots & 0 \\\hline
\vdots & \vdots & \ddots & \vdots \\\hline
0 & 0 & \cdots & J_{b_{k}}(\gamma_{k})
\end{array}\!\!\right]
\]
for some not necessarily distinct integers $b_{1}, b_{2}, \ldots, b_{k} \in \mathbb{Z}_{\ge 1}$ and eigenvalues $\gamma_{1}, \ldots, \gamma_{k} \in \mathbb{C}$.  
The Jordan canonical form is unique up to reordering the pairs $(b_{i}, \gamma_{i})$.   
Notice that for any $\gamma \in \mathbb{C}$, we can form a partition $\lambda^{X}_{\gamma}$ with parts $\{b_{i} : \gamma_{i} = \gamma\}$.  
Define the \emph{Jordan partition multiset} of $X$ to be the multiset of partitions $\{\lambda^{X}_{\gamma} \neq \emptyset \;|\; \gamma \in \mathbb{C}\}$.  

The $\gamma_{i}$ in the Jordan canonical form are the eigenvalues of $X$.  
The \emph{algebraic multiplicity} of any $\gamma \in \mathbb{C}$ in $X$ is the sum over $b_{i}$ with $\gamma_{i} = \gamma$.  
The \emph{geometric multiplicity} of $\gamma$ in $X$ is the number of Jordan blocks in which $\gamma_{i}$ appears.

\begin{defn}
A linear operator $L \in \mathrm{End}(\mathbb{C}^{n})$ with Jordan form as above is:
\begin{itemize}
\item \emph{semisimple} if every $b_{i} = 1$ in its Jordan form;  

\item \emph{regular} if the geometric multiplicity of each eigenvalue is $1$;

\item \emph{subregular} if there is a unique eigenvalue $\gamma$ with geometric multiplicity $> 1$, this multiplicity is $2$, and one of the Jordan blocks in which $\gamma$ appears is $J_{1}(\gamma)$. Equivalently, the degree of the minimal polynomial $\mu_{L}(t)$ is $n-1$.

\end{itemize}
\end{defn}

We fix the following convention and notation for subregular operators going forward.

\begin{const}
\label{subregular_construction}
Fix $m \in \{0, \ldots, n-2\}$ and positive integers $b_{1}, \ldots, b_{m}, b_{m+1}$ with $b_{1} + \cdots + b_{m} + b_{m+1} = n-1$.
For $m+1$ distinct complex numbers  $\gamma_{1}, \ldots, \gamma_{m}, \gamma_{m+1} \in \mathbb{C}$, define a linear operator 
\[
L = 
J_{b_{1}}(\gamma_{1}) 
\oplus 
\cdots
\oplus 
J_{b_{m}}(\gamma_{m}) 
\oplus 
J_{b_{m+1}}(\gamma_{m+1})
\oplus 
J_{1}(\gamma_{m+1})
\in \mathrm{End}_{\mathbb{C}}(\mathbb{C}^{n}).
\]
We introduce a corresponding indexing of the basis vectors 
\[
\vec{e}_{i, j} = \vec{e}_{j + \sum_{r < i} b_{i}}
\qquad\text{for $i \in \{1, \ldots, m+1\}$ and $1 \le j \le b_{i}$}
\]
\end{const}

\subsection{Hessenberg Varieties}
\label{section:HessPrelims}

Let $\Phi^+_n=\{(i,j)\mid 1\leq i<j\leq n\}$; we identify $(i,j)$ with the positive root $\vec{e}_i-\vec{e}_j$ in the root system of type $A_{n-1}$.  
Under this identification the root poset is the partial order $\preceq$ with
\[
(j, k) \preceq (i, l)
\qquad\text{if and only if}
\qquad
\text{$i \le j$ and $k \le l$}.
\]
A subset $I \subseteq \Phi^{+}_{n}$ is an \emph{order coideal} (also known as a \emph{lower order ideal}) if $(j, k) \preceq (i, l)$ and $(i, l) \in I$ together imply that $(j, k) \in I$.  

Given a coideal $I \subset \Phi^{+}_n$, let $\mathfrak{g}_I\subset \mathfrak{g}$ be the (vector) subspace of matrices whose $(j,i)$-th entry is 0 for all $(i,j)\in \Phi^{+}_{n} \setminus I$.
This subspace is invariant under conjugation by any upper triangular matrix, so the group $B$ acts on $\mathfrak{g} / \mathfrak{g}_{I}$.  

Now consider the vector bundle 
$\mathcal{V} = G\times_{B} \mathfrak{g}\mathfrak{l}_n/\mathfrak{g}_I$
over $\fl$, 
where
\[
G\times_{B} \mathfrak{g}\mathfrak{l}_n/\mathfrak{g}_I
= 
G\times \mathfrak{g}\mathfrak{l}_n/\mathfrak{g}_I
\Big/
\{ (g, m + \mathfrak{g}_I) \sim (gb^{-1}, bmb^{-1}+\mathfrak{g}_I) \;|\; b \in B\}.
\]
For any operator $X \in \mathfrak{g}$, we have a section 
\[
\sigma_X: \fl \rightarrow\mathcal{V}
\qquad\text{by}\qquad
\sigma_X(gB)=(g,\overline{g^{-1}Xg}).
\]

Using ideas from Abe--Fujita--Zeng~\cite{abefujitazeng}, we define the \emph{Hessenberg variety} $\hessSch(X;I)$ as the zero scheme of the section $\sigma_{X}$.  
Despite the term ``variety,'' $\hessSch(X;I)$ is in fact a scheme which may not be reduced or irreducible.  
However, Abe–Fujita–Zeng~\cite{abefujitazeng} show that 
if $X$ is regular and $(i,i+1) \in I$ for $i=1,2,\ldots, n-1$, then $\hessSch(X;I)$ is reduced. 

The set of closed points in $\hessSch(X;I)$ admits a description in terms of flags; a proof for this long-known folklore result was given in~\cite[Proposition 8]{inskotymoczkowoo}.  The \emph{Hessenberg function} $h_I:[n] \rightarrow [n]$ is defined by $h_I(i)=\max\big(\{i\} \cup \{j\mid (i,j)\in I\}\big)$.  Then 
\[
\text{closed points of $\hessSch(X;I)$}
=
\left\{F_{\bullet} \in \fl \mid X\left(F_i\right) \subset F_{h_I(i)}\right\}.
\]

The following fact was first proved by Anderson and Tymoczko~\cite[Corollary 3.3]{AndersonTymoczko} using a degeneracy locus argument.  
As a preview of our proof strategy in Theorem~\ref{thm:componentclass}, we recall an alternate proof using ideas from Abe, Fujita, and Zeng in~\cite[proof of Corollary 4.2]{abefujitazeng}.  

\begin{thm}[{\cite[Corollary 3.3]{AndersonTymoczko}}]\label{thm:hessclass}
If $\dim(\hessSch(X; I)) = |I|$, then
\[
[\hessSch(X; I)] = \prod_{(i, j) \not\in I} \left( x_{i} - x_{j} \right).
\]
\end{thm}

\begin{proof}
    Let $c=\binom{n}{2}-|I|$.  Fix some sequence $\Phi_{n}^{+}=I_0\supset I_1 \supset \cdots\supset I_c=I$ of coideals such that $|I_{a-1}\setminus I_{a}|=1$ for all $a$; let $(i_a,j_a)=I_{a-1}\setminus I_{a}$.  For each $a$, we have a line bundle $\mathcal{M}_a=G\times_B \mathfrak{g}_{I_{a-1}}/\mathfrak{g}_{I_a}$ on $\fl$, defined as the quotient of $G\times \mathfrak{g}_{I_{a-1}}/\mathfrak{g}_{I_a}$ by the $B$-action $b\cdot(g,m)=(gb^{-1},bmb^{-1})$.  We also have a section $\sigma'_{X,a}: \hessSch(X;I_{a-1})\rightarrow \mathcal{M}_a\mid_{\hessSch(X;I_{a-1})}$ defined by $\sigma'_{X,a}(gB)=(g,g^{-1}Xg)$.  (Note this section is defined only over $\hessSch(X;I_{a-1})$, not over $\fl$.)

    Since $\hessSch(X;I_a)$ is the zero scheme of a section (namely $\sigma'_{X,a}$) of a line bundle (namely $\mathcal{M}_a$) over $\hessSch(X;I_{a-1})$, $\dim(\hessSch(X;I_{a-1}))-\dim(\hessSch(X;I_a))\leq 1$.  By our hypothesis that $\dim(\hessSch(X;\Phi^{+}_{n} ))-\dim(\hessSch(X;I))=c$, we have that $\dim(\hessSch(X;I_{a-1}))-\dim(\hessSch(X;I_a))=1$ for all $a$.  This implies that $[\hessSch(X;I_a)]=[\hessSch(X;I_{a-1})]c_1(\mathcal{M}_a)$.

    Now note that $\mathfrak{g}_{I_{a-1}}/\mathfrak{g}_{I_a}$ is spanned by a matrix $m_a$ with a $1$ in the $(j_a,i_a)$-th entry and $0$'s everywhere else, and, given $b\in B$, $bm_ab^{-1} \in (b_{j_{a}j_{a}}b_{i_{a}i_{a}}^{-1})m_a + \mathfrak{g}_{I_a}$.  Hence, $\mathcal{M}_a\cong\weightlb_{\vec{e}_{j_a}-\vec{e}_{i_a}}$.  Therefore, $c_1(\mathcal{M}_a)=x_{i_a}-x_{j_a}$, and the theorem follows.
\end{proof}

We now discuss Poincar\'{e} polynomials and point-counting; in order to do so we note that the affine paving result of~\cite{tymoczko2006linear} proves that, for $X\in \mathrm{Mat}_{n}(\mathbb{C})$, the Poincar\'{e} polynomial of $\hess(X; I)$ depends only on the Jordan partition multiset in the sense of Section~\ref{sec:JordanTerms}.  
Now let $\mathbb{F}_{q}$ denote the finite field with $q$ elements.  The following fact derives from general ideas surrounding the proof of the Weil conjectures, and the reader can find the relevant details worked out in~\cite[Theorem 3.6]{escobar2022hessenberg}.

\begin{thm}[$q$-point Counting]
\label{thm:QCOUNT}
Let $X \in \mathrm{Mat}_{n}(\mathbb{C})$ and $\overline{X}\in \mathrm{Mat}_{n}(\mathbb{F}_{q})$ be Jordan canonical form matrices with equal Jordan partition multisets. 
In particular we assume that $\mathbb{F}_{q}$ contains at least as many elements as $X$ (and $\overline{X}$) has distinct eigenvalues.  
Then
$$
\operatorname{Poin}(\hess(X; I);q^{1/2})  = \# (\hess(\overline{X}; I)(\FF _q)),
$$
where $\hess(\overline{X}; I)\left(\mathbb{F}_q\right)$ is the set of closed $\FF_{q}$-points of $\hess(\overline{X}; I)$.
\end{thm}

\begin{rem}
If they wish, the sophisticated reader can replace all the point counting over $\mathbb{F}_{q}$ in this paper with analogous computations in the Grothendieck ring of varieties.  
\end{rem}

For the remainder of the paper, we consider the Hessenberg variety defined by using the coideal
\[
\Delta:=\{
(i, i+1) \;|\; 1 \le i \le n-1
\},
\]
which has associated Hessenberg function $h_{\Delta}(i)=i+1$ for all $i\le n-1$. 
\begin{itemize}
\item When $N$ is a regular $n\times n$ nilpotent matrix,~\cite[Theorem 25]{tymoczko2003decomposing} shows that the Hessenberg variety $\hessSch(N;\Delta)$ is the \emph{Peterson variety} $\Pet_n$. We have \begin{equation}\label{eq:Poin_Pet_n}
\operatorname{Poin}(\operatorname{Pet}_{n};t^{1/2})=(t+1)^{n-1}.  
\end{equation}

\item When $S$ is a regular $n\times n$ semisimple matrix, the Hessenberg variety $\hessSch(S;\Delta)$ is the \emph{permutahedral variety} $\Perm_n.$
\end{itemize}

\begin{prop}{\cite[Proposition 3.2]{insko2024regularhessenbergvarietiesminimal}}\label{prop:regular_case}
    If $L$ is an $n\times n$ regular matrix, then  $\hessSch(L;\Delta)$ is irreducible and its dimension is $n-1$.
\end{prop}

In particular, both $\Pet_n$ and $\Perm_n$ are irreducible and have dimension $n-1$.

\begin{prop}\label{prop:expected_dimension}
    For every $n\times n$ matrix $L$, the Hessenberg variety $\hessSch(L;\Delta)$ is equidimensional if $\dim \hessSch(L;\Delta)=n-1$.
\end{prop}
\begin{proof}
    When $\dim \hessSch(L;\Delta)=n-1$, the codimension of $\hessSch(L;\Delta)$ in the flag variety $\fl[n]$ is $\binom{n-2}{2}$.  Since $\hessSch(L;\Delta)$ is, by definition, the zero scheme of a section of a vector bundle of rank $\binom{n-2}{2}$, it is a local complete intersection.  Therefore, $\hessSch(L;\Delta)$ is Cohen--Macaulay and hence equidimensional.  As a consequence, each component has dimension $n-1$.
\end{proof}

\section{The Poincar\'e polynomial}\label{SSec31}

This section proves an alternative statement of Theorem~\ref{thm:introthm1} that involves the Poincar\'{e} polynomial $\Poin(\hessSch(L;\Delta); t^{1/2})$.  
In general, the degree of this polynomial is the dimension of $\hessSch(L;\Delta)$, and its leading coefficient is the number of top-dimensional components.  
With Proposition~\ref{prop:expected_dimension}'s equidimensionality condition, Theorem~\ref{thm:introthm1} is equivalent to the following.  

\begin{thm}[Equivalent to Theorem~\ref{thm:introthm1}]
\label{thm:subregular_case_Poin}
The polynomial 
\[
\Poin(\hessSch(L;\Delta); t^{\frac{1}{2}})
\]
has degree $n-1$, and its leading coefficient is $b_{m+1} \times \prod_{i=1}^m(b_i+1)$.
\end{thm}

For later sections, the essential result in this section is the following corollary of Theorems~\ref{thm:subregular_case_Poin} and~\ref{thm:hessclass}.

\begin{cor}
Writing $[\hessSch(L;\Delta)]$ for the class of $\hessSch(L;\Delta)$, we have
\begin{equation}
[\hessSch(L;\Delta)] = \prod_{(i, j) \not\in \Delta} \left( x_{i} - x_{j} \right).
\end{equation}     
 \end{cor}

The contents of this section may nevertheless be of independent interest.  In Section~\ref{section:poincare} we prove Theorem~\ref{thm:subregular_case_Poin} by developing a new combinatorial recursion on the Poincar\'{e} polynomials for the family of all regular and subregular $\Delta$-Hessenberg varieties.  
In Sections~\ref{sec:nilpotentpoincare} and~\ref{sec:semisimplepoincare} we use this to give explicit formulas for the cases of nilpotent and semisimple operators.  
Finally Section~\ref{sec:TymoczkoComparison} compares our result to Tymoczko's tableaux formula for $\Poin(\hessSch(L;\Delta);t^{\frac{1}{2}})$.

\subsection{The Poincar\'{e} Recursion}
\label{section:poincare}

Recall the operator $L$ and values $m$, $b_{i}$, and $\gamma_{i}$ from Construction~\ref{subregular_construction}.  Let
\[
\mathcal{A} = 
[0, b_{1}]
\times 
[0, b_{2}]
\times
\cdots
\times
[0, b_{m}]
\times
[1, b_{m+1}],
\qquad\text{where $[r, s] = \{r, r+1, \ldots, s\}$.}
\]
For each $A = (a_{1}, \ldots, a_{m+1}) \in \mathcal{A}$, define matrices
\[
M_{A}^{R} = J_{a_{1}}(\gamma_{1}) \oplus \cdots \oplus J_{a_{m+1}}(\gamma_{m+1})
\in \mathrm{Mat}_{|A|}(\mathbb{C})
\]
and
\[
M_{A}^{S} = M_{A}^{R} \oplus J_{1}(\gamma_{m+1}) 
\in \mathrm{Mat}_{1 + |A|}(\mathbb{C}),
\]
with the superscripts denoting that $M_{A}^{R}$ is \underline{R}egular and $M_{A}^{S}$ is \underline{S}ubregular.  
Further define
\[
P_{A}^{R}(t) = \Poin(\hessSch(M_{A}^{R}; \Delta); t^{\frac{1}{2}})
\qquad\text{and}\qquad
P_{A}^{S}(t) = \Poin(\hessSch(M_{A}^{S}; \Delta); t^{\frac{1}{2}}),
\]
where we abuse notation by writing $\Delta$ for the minimal indecomposable coideal of any size.  
Let
\[
B = (b_{1}, \ldots, b_{m+1}).
\]
Then by definition $L = M_{B}^{S}$, and therefore $\Poin(\hessSch(L; \Delta); t^{\frac{1}{2}}) = P_{B}^{S}(t)$.

\begin{thm}
\label{thm:CombinatorialPoincare}
We have the combinatorial recurrence relation
\[
P_{B}^{S}(t)
=
g^{R}_{B}(t)  P_{B}^{R}(t)
+
\sum_{\substack{A \in \mathcal{A} \\ A \neq B}}
\left(
\prod_{\substack{i \in [m] \\ a_{i} \neq b_{i}}} (t-1) t^{b_{i} - a_{i} - 1}
\right)
\Big(
g_{A}^{R}(t) P_{A}^{R}(t)
+
g_{A}^{S}(t) P_{A}^{S}(t)
\Big),
\]
where $g_{A}^{S}(t)$ and $g_{A}^{R}(t)$ are defined by:
\[
(g_{A}^{R}(t), g_{A}^{S}(t))
= 
\begin{cases}
\big( t + 1, (t-1)^{-1} \big)  & \text{if $b_{m+1} = a_{m+1} = 1$}, \\
\big(t, (t-1)^{-1} \big)  & \text{if $b_{m+1} = a_{m+1} > 1$}, \\
(t^{b_{i}}, t^{b_{m+1} - a_{m+1 } - 1})  & \text{if $b_{m+1} > a_{m+1} = 1$,} \\ 
\big((t-1)t^{b_{i} - a_{i}}, t^{b_{m+1} - a_{m+1 } - 1}\big) & \text{if $b_{m+1} > a_{m+1} > 1,$}
\end{cases}
\]
\end{thm}

We prove Theorem~\ref{thm:CombinatorialPoincare} at the end of the subsection, after several lemmas.  First, however, we address the connection to Theorem~\ref{thm:subregular_case_Poin}.  
Now and in the remainder of the section, we write $f_{A}^{S}(t)$ and $f_{A}^{R}(t)$ for the respective coefficients of $P_{A}^{S}(t)$ and $P_{A}^{R}(t)$ in Theorem~\ref{thm:CombinatorialPoincare}, so that
\begin{equation}
\label{eq:f_polynomial_def}
f_{A}^{X}(t) = g_{A}^{X}(t) \left(
\prod_{\substack{i \in [m] \\ a_{i} \neq b_{i}}} (t-1) t^{b_{i} - a_{i} - 1}
\right)
\qquad\text{for $X \in \{R, S\}$}.
\end{equation}

\begin{proof}[Proof of Theorem \ref{thm:subregular_case_Poin} conditioned on Theorem~\ref{thm:CombinatorialPoincare}]
Throughout the proof we use the fact, taken from Proposition~\ref{prop:regular_case}, that 
\[
\text{$P_{A}^{R}(t)$ has degree $(\textstyle\sum A)-1$ and leading coefficient $1$.}
\]
Now proceed by induction on $n$.  
Our base case is $n=2$, in which case $B = (1)$, so $P_{B}^{R}(t) = 1$, and Theorem~\ref{thm:CombinatorialPoincare} tells us that
\begin{equation}
\label{eq:Poincare_n=2_case}
P_{(1)}^{S}(t) 
= 
(t+1)P_{(1)}^{R}(t)
=
t+1,
\end{equation}
which has degree $n-1 = 1$ and leading coefficient $b_{m+1} \times \prod_{i=1}^m(b_i+1) = 1$.   

When $n>2$, Theorem \ref{thm:CombinatorialPoincare} can be restated as the recursive formula
\[
P_{B}^{S}(t)
=
\sum_{A \in \mathcal{A}}
f_{A}^{R}(t) P_{A}^{R}(t)
+
\sum_{\substack{A \in \mathcal{A} \\ A \neq B}}
f_{A}^{S}(t) P_{A}^{S}(t).
\]
Therefore,
\[
\deg(P_{B}^{S})
=
\max\Big(
\big\{
\deg( f_{A}^{R}) + \deg(P_{A}^{R})
\;\big|\; A \in \mathcal{A}
\big\}
\cup
\big\{ 
\deg( f_{A}^{S}) + \deg( P_{A}^{S} )
\;\big|\; A \in \mathcal{A} \setminus \{B\} 
\big\}
\Big).
\]
We now inspect the potential maxima case-by-case.  For the regular case,
\[
\deg(f_{A}^{R}) + \deg(P_{A}^{R})
=
\Big(
\sum_{i = 1}^{m} (b_{i} - a_{i}) 
+ 
(b_{m+1} - a_{m+1} + 1)
\Big)
+ 
\Big(
\sum_{i = 1}^{m+1} a_{i}
- 
1
\Big)
=
n
-
1,
\]
whereas in the subregular case we have, by induction,
\[
\deg(f_{A}^{S}) + \deg(P_{A}^{S})
=
\Big(
\sum_{i = 1}^{m+1} (b_{i} - a_{i}) 
-
1
\Big)
+
\Big(
1 
+ 
\sum_{i = 1}^{m+1} a_{i}
- 
1
\Big)
=
n
-
2.
\]
Thus $\deg(P_{B}^{S}) = n-1$, and its leading coefficient is the sum of the leading coefficients of $f_{A}^{R}(t) P_{A}^{R}(t)$ over all $A \in \mathcal{A}$; one verifies directly that the leading coefficient of each summand is $1$, so the sum is $|\mathcal{A}| = b_{m+1} \times \prod_{i=1}^{m} (b_{i} + 1)$.
\end{proof}

In the remainder of the subsection we state and prove several structural properties of subregular $\Delta$-Hessenberg varieties needed for the proof of Theorem~\ref{thm:CombinatorialPoincare} and  later results.  

\paragraph{Convention on the underlying field $\mathbb{K}$:} 
In the remainder of this section we work over an arbitrary field $\mathbb{K}$ that contains at least $m+1$ elements, so that our results apply to both $\mathbb{K} = \CC$ and $\mathbb{K} = \FF_{q}$ (as long as $q \ge m+1$) unless we specifically state otherwise.

\bigskip

For a given nonzero line $\langle \vec{v} \rangle \subseteq \mathbb{K}^{n}$, we define
\[
C_{\langle \vec{v} \rangle} = \{F_{\bullet} \in \hess(L; \Delta) \;|\; F_{1} = \langle \vec{v} \rangle \}.
\]

\begin{lem}
\label{lem:point_count_helper}
If $\dim(\sum_{i\ge0}\mathbb{K} L^{i}\vec{v}) = \ell$ for some nonzero $\vec{v} \in \mathbb{K}^{n} \setminus \{0\}$, then every flag $F_{\bullet} \in C_{\langle \vec v \rangle}$ has
\[
F_{k} =\langle \vec v,  L\vec  v, L^{2}\vec v, \ldots,   L^{k-1}\vec v \rangle
\qquad\text{for all $k \in \{1, \ldots, \ell\}$}.
\]
\end{lem}
\begin{proof}
As $\sum_{i\ge 0} \mathbb{K} L^{i} \vec{v}$ is a  vector subspace of $\mathbb{K}^{n}$ with finite-dimensional, $\ell \le n$.  
Now proceed by induction on $k$.  
The base case is immediate as $\langle \vec v \rangle = F_{1}$.  
If $F_{k-1} = \langle \vec v,L\vec v,\ldots, L^{k-2}\vec v \rangle$, then by assumption 
$$ F_{1} + LF_{k-1} = \langle \vec v, L\vec v,L^{2}\vec v,\ldots, L^{k-1}\vec v \rangle \subseteq F_{k}.$$  
Finally, the definition of $\ell$ and Nakayama's lemma imply that $\{\vec v,L\vec v,L^2\vec v,\ldots, L^{k-1}\vec v\}$ is linearly independent for $k \le \ell$, giving the desired equality.
\end{proof}

We now arrive at the key computational lemma for the section.

\begin{lem}
\label{lem:subregular_case}
For $\vec{v} = \lambda_{n} \vec{e}_{n} + \sum_{i, j} \lambda_{i, j} \vec{e}_{i, j}$ and $U = \sum_{i \ge 0} \mathbb{K} L^{i}\vec{v}$ as above, we have:
\begin{enumerate}
\item $U$ is a proper $L$-invariant subspace, and $L|_{U}$ is a regular operator;

\item the algebraic multiplicity of $\gamma_{i}$ as an eigenvalue of $L|_{U}$ is 
\[
r_{i} = \begin{cases}
1 & \text{if $i = m+1$, $\lambda_{n} \neq 0$, and $\lambda_{i, 1} = 0$,} \\
\max\big( \{0\} \cup \{j \;|\; \lambda_{i, j} \neq 0\}\big) & \text{in all other cases,}
\end{cases}
\]
and in particular $\dim(U) = \sum_{i=1}^{m+1} r_{i}$.

\item the transformation $L_{\langle \vec v \rangle} 
\in \mathrm{End}_{\mathbb{K}}\big(
\mathbb{K}^{n}
\big/
\sum_{i\ge 0} \mathbb{K} L^{i} \vec{v}
\big)$ induced by $L$ is, under an appropriate choice of coordinates, either:
\begin{itemize}
\item if $\lambda_{n} = 0$ and $r_{m+1} \neq b_{m+1}$: $M^{S}_{A}$ for $A = (b_{1}-r_{1}, \ldots, b_{m} - r_{m}, b_{m+1} - r_{m+1}) \in \mathcal{A}\setminus \{B\}$, or

\item otherwise: $M^{R}_{A}$ for $A = (b_{1}-r_{1}, \ldots, b_{m} - r_{m}, b_{m+1} - r_{m+1} + 1) \in \mathcal{A}$.

\end{itemize}
\end{enumerate}
\end{lem}
\begin{proof}
By assumption, $LU = \sum_{i \ge 1} \mathbb{K} L^{i} \vec{v} \subseteq U$, so $U$ is $L$-invariant.  Moreover, $\ell$ is minimal such that $L^{\ell} \vec{v} \in \mathbb{K}\operatorname{-span}\{\vec{v}, L\vec{v}, \ldots, L^{\ell-1}\vec{v}\}$, so the minimal polynomial $M_{L, \vec{v}}(t) = \mu_{L|_{U}}(t)$ has degree $\ell$.  The characteristic polynomial also has degree $\ell$, so $L$ is regular.  This finally implies that $U \neq \mathbb{K}^{n}$, proving (1), since $L_{\mathbb{K}^{n}} = L$ is not regular.  

For (2), denote by $V^{(\gamma_{i})}$ and $U^{(\gamma_{i})}$ the generalized $\gamma_{i}$-eigenspaces of $L$ and $L|_{U}$, respectively.  
Given that $L|_{U}$ is regular, its algebraic multiplicity at $\gamma_{k}$ is exactly
\[
r'_{k} = \min \{k \;|\; \text{$(L|_{U} - \gamma_{i})^{k} U^{(\gamma_{i})} = 0$}\}.
\]
We show that this agrees with the given $r_{k}$ directly.  
The operator $\prod_{i \in [m+1] \setminus \{k\}} (L - \gamma_{i})^{r_{i}'}/(\gamma_{k} - \gamma_{i})^{r_{i}'}$ maps $U$ onto $U^{(\gamma_{k})}$, and moreover commutes with $L$, so
\[
U^{(\gamma_{k})} = 
\mathbb{K}\operatorname {-span}
\{\vec{v}_{k}, L \vec{v}_{k}, \ldots, L^{\ell-1} \vec{v}_{k}\}
\qquad\text{where}\qquad
\vec{v}_{k}
=
\prod_{\substack{i \in [m+1] \\ i \neq k}} \frac{(L - \gamma_{i})^{r_{i}'}}{(\gamma_{k} - \gamma_{i})^{r_{i}'}}  \vec{v}.
\]
Using the explicit description of $\vec{v}$, we see that, if $k = m+1$, $\lambda_{n} \neq 0$, and $\lambda_{m+1, 1} = 0$, we have $\vec{v}_{k} = \vec{e}_{n}$, and otherwise
\[
\vec{v}_{k} \in \vec{e}_{k, r_{k}} + \mathbb{K}\operatorname{-span}\{\text{$\vec{e}_{k, j}$ for $j < r_{k}$ and $\vec{e}_{n}$ if $k = m+1$}\}.
\]
Now use the explicit action of $L$ to compute that 
\[
U^{(\gamma_{k})}
\quad\text{has basis}\quad
\begin{cases}
\{\vec{e}_{n}\} & \text{if $k = m+1$, $\lambda_{n} \neq 0$, and $\lambda_{k, r_{k}} = 0$,} \\[1ex]
\!\!\!
\begin{array}{l}
\{ \lambda_{n} \vec{e}_{n} + \lambda_{k, r_{k}} \vec{e}_{k, r_{k}} \} \\
\quad \cup 
\{\vec{e}_{k, j} \;|\; 1 \le j < r_{k} \}
\end{array} 
& \text{if $k = m+1$, $\lambda_{n} \neq 0$, and $\lambda_{k, r_{k}} \neq 0$,} \\[3ex]
\{\vec{e}_{k, j} \;|\; 1 \le j \le r_{k} \} & \text{if $k = m+1$ and $\lambda_{n} =0$,} \\[1ex]
\{\vec{e}_{k, j} \;|\; 1 \le j \le r_{k} \} & \text{if $k \neq m+1$.}
\end{cases}
\]
Indeed, these sets have a triangular relationship to $\{(L - \gamma_{k})^{i} \mathbf{v}_{k} \;|\; 0 \le i \le r_{k}'\}$ and therefore to $\{L^{i} \vec{v}_{i} \;|\; 0 \le i \le r_{k}'\}$. 
We therefore see that $r_{k}' = \dim(U^{(\gamma_{k})}) = r_{k}$, giving (2).

For (3), the above description gives that  $V^{(\gamma_{k})}/U^{(\gamma_{k})}$ has basis $\{\vec{e}_{k, j} + U^{(\gamma_{i})} \;|\; j > r_{k} \}$ for each $1 \le k \le m$, and if $k = m+1$ then
\[
V^{(\gamma_{k})}/U^{(\gamma_{k})}
\quad\text{has basis}\quad
\begin{cases}
\{\vec{e}_{k, j} + U^{(\gamma_{k})} \;|\; 1 \le j \le b_{k}\} & \text{if $\lambda_{n} \neq 0$ and $\lambda_{k, r_{k}} = 0$,} \\[1ex]
\{\vec{e}_{k, j} + U^{(\gamma_{k})} \;|\; r_{k} \le j \le b_{j} \}
& \text{if $\lambda_{n} \neq 0$ and $\lambda_{k, r_{k}} \neq 0$,} \\[1ex]
\!\!\!\begin{array}{l}
\{\vec{e}_{k, j} + U^{(\gamma_{k})}\;|\; r_{k} < j \le b_{j} \} \\
\quad \cup \{\vec{e}_{n} + U^{(\gamma_{k})} \}
\end{array}
& \text{if $\lambda_{n} = 0$.} \\[1ex]
\end{cases}
\]
We now consider the matrix (with respect to these bases) of the linear transformation induced by $L$ on $V^{(\gamma_{k})}/U^{(\gamma_{k})}$.  
If $k = m+1$, $\lambda_{n} = 0$, and $r_{m+1} \neq b_{m+1}$ (to avoid the case that $\{\vec{e}_{k, j} \;|\; r_{k} < j \le b_{j}\} = \emptyset$), then this matrix will be $J_{b_{m+1} - r_{m+1}}(\gamma_{m+1}) \oplus J_{1}(\gamma_{m+1})$.  
In all other cases, this matrix will have a single Jordan block: $J_{b_{m+1} - r_{m+1} + 1}(\gamma_{m+1})$ if $k = m+1$ and $J_{b_{k} - r_{k}}(\gamma_{k})$ otherwise.  
The transformation $L_{\langle \vec{v} \rangle}$ can therefore be realized as the direct sum of the Jordan blocks described above, completing the proof.
\end{proof}

Going forward we match the notation of Lemma~\ref{lem:subregular_case} and write
\[
L_{\langle \vec v \rangle} 
\in \mathrm{End}_{\mathbb{K}}\big(
\mathbb{K}^{n}
\big/
\sum_{i\ge 0} \mathbb{K} L^{i} \vec{v}
\big)
\]
for the linear transformation induced by $L$ on the quotient.  

\begin{prop}
\label{prop:bijection}
With $\ell = \dim( \sum_{i \ge 0} \mathbb{K} L^{i} \vec{v})$ as above, there is a bijection between the sets $C_{\langle \vec v \rangle}$ and $\hess(L_{\langle \vec v \rangle}; \Delta)$ given by the following map:
\[
\begin{array}{rcl}
C_{\langle \vec v \rangle}
&\to& \hess(L_{\langle \vec v \rangle}; \Delta) \\
F_{\bullet} & \mapsto & \big( F_{\ell+1}/F_{\ell}
\subseteq 
\cdots 
\subseteq
F_{n}/F_{\ell}
\big)
\end{array}.
\]

\end{prop}
\begin{proof}
Lemma~\ref{lem:point_count_helper} shows that the given map is well-defined; we construct an inverse.  
For each flag $F'_\bullet$ in $\hess(L_{\langle \vec v \rangle};\Delta)$, we define a flag $F_{\bullet} \in \fl$ by setting
\[
F_{k} = \langle \vec v, L\vec v, \ldots, L^{k-1}\vec v\rangle
\qquad\text{for $k \in \{1, \ldots, \ell\}$}
\]
and for $k \in \{\ell + 1, \ldots, n\}$, 
\[
\text{$F_{k} \subseteq \mathbb{K}^{n}$ such that}\qquad
\langle \vec v, L\vec v, \ldots, L^{\ell-1}\vec v\rangle \subseteq F_{k}
\qquad\text{and}\qquad
F_{k}/\langle \vec v, L\vec v, \ldots, L^{\ell-1}\vec v\rangle = F_{k-\ell}'.
\] 
As $L_{\langle \vec v \rangle}F_k'\subseteq F_{k+1}'$, it follows that $F_{\bullet}$ belongs to $\hessSch(L;\Delta)$ and, in particular, $C_{\langle v \rangle}$. Moreover, $F_{\bullet}$ maps to $F'_\bullet$ under the proposed bijection, so $F_{\bullet}' \mapsto F_{\bullet}$ is an inverse.
\end{proof}

\begin{proof}[Proof of Theorem~\ref{thm:CombinatorialPoincare}]
We now restrict our attention to the case $\mathbb{K} = \mathbb{F}_{q}$, $q \ge m+1$.
By Theorem~\ref{thm:QCOUNT} the Poincar\'{e} polynomial at $t^{1/2} = q$ counts $\#\hess(L; \Delta)(\mathbb{F}_{q})$.  
Since $\hess(L; \Delta)$ is the disjoint union of the $C_{\langle \vec{v} \rangle}$, Proposition~\ref{prop:bijection} tells us that
\[
P_{B}^{S}(q)
=
\# (\hess(L; \Delta)(\FF _q))
= 
\sum_{\substack{\text{lines} \\ \langle \vec{v} \rangle \subseteq \FF_{q}^{n}}} \# C_{\langle \vec v \rangle}
=
\sum_{\substack{\text{lines} \\ \langle \vec{v} \rangle \subseteq \FF_{q}^{n}}} \# (\hess(L_{\langle \vec{v} \rangle}; \Delta)(\FF _q)).
\]
Lemma~\ref{lem:subregular_case} implies that each $L_{\langle \vec{v} \rangle}$ is, when written in the appropriate choice of coordinates, $M_{A}^{R}$ for some $A \in \mathcal{A}$ or $M_{A}^{S}$ for some $A \in \mathcal{A} \setminus \{B\}$.  Let
\[
\tilde{f}^{X}_{A}(q) = \#\{\text{lines $\langle \vec{v} \rangle \subseteq \FF_{q}^{n}$} \;|\; \text{$L_{\langle \vec{v}\rangle}$ is $M_{A}^{X}$}\}
\qquad\text{for $X \in \{R, S\}$}.
\]
Then we have 
\[
P^{S}_{B}(q) 
=
\sum_{A \in \mathcal{A}}
\tilde{f}_{A}^{R}(q) P_{A}^{R}(q)
+
\sum_{\substack{A \in \mathcal{A} \\ A \neq B}}
\tilde{f}_{A}^{S}(q) P_{A}^{S}(q).
\]
What remains to be shown is that each $\tilde{f}^{X}_{A}(q)$, $X \in \{S, R\}$, is the corresponding polynomial $f_{A}^{X}$ from~\eqref{eq:f_polynomial_def}; we make heavy use of the characterizations given in Lemma~\ref{lem:subregular_case}.

The coefficient $\tilde{f}^{S}_{A}(q)$ counts the lines $\langle \vec{v} \rangle$ for $\vec{v} = \lambda_{n} \vec{e}_{n} + \sum_{i, j} \lambda_{i, j} \vec{e}_{i, j}$ that satisfy the following conditions. 
First, for each $i\in[m+1]$, $\lambda_{i, b_{i} - a_{i}} \neq 0$ and $\lambda_{i, j} = 0$ for $b_{i} - a_{i} < j \le b_{i}$.
Second, $\lambda_{n} = 0$.  
We count this set by first counting vectors and then dividing by $(q-1)$:
\[
\tilde{f}^{S}_{A}(q) = (q-1)^{-1}\prod_{\substack{i \in [m+1] \\ a_{i} \neq b_{i}}} (q-1) q^{b_{i} - a_{i} - 1}.
\]
Indeed, each vector is determined by, for each $i$ with $a_{i} \neq b_{i}$, the choice of a nonzero coefficient $\lambda_{i, b_{i} - a_{i}}$ and then $b_{i} - a_{i}-1$ arbitrary coefficients $\lambda_{i, j}$ for $1 \le j < b_{i} - a_{i}$.

The coefficient $\tilde{f}^{R}_{A}(q)$ counts the lines $\langle \vec{v} \rangle$ where $\vec{v} = \lambda_{n} \vec{e}_{n} + \sum_{i, j} \lambda_{i, j} \vec{e}_{i, j}$ has the following properties.  First, for each $i < m+1$, we have $\lambda_{i, b_{i} - a_{i}} \neq 0$ and $\lambda_{i,j} = 0$ for each $j$ with $b_{i} - a_{i} < j \le b_{i}$.
Second, any one of the following mutually disjoint conditions holds:
\begin{enumerate}
\item $b_{m+1} = a_{m+1}$, $\lambda_{n} \neq 0$, and $\lambda_{m+1, j} =0$ for all $2 \le j \le b_{m+1}$, 

\item $b_{m+1} > a_{m+1} \ge 1$, $\lambda_{n} \neq 0$, and denoting $r = b_{m+1} - a_{m+1} + 1$, we have $\lambda_{m+1, r} \neq 0$ and $\lambda_{m+1,j} = 0$ for each $j$ with $r < j \le b_{m+1}$, or 

\item $a_{m+1} = 1$, $\lambda_{n} = 0$, and $\lambda_{m+1, b_{m+1}} \neq 0$.  

\end{enumerate}  
As above, we count the vectors satisfying these conditions and divide by $(q-1)$.  
\[
\text{In case 1:}
\qquad
\text{$a_{m+1} = b_{m+1},$ and there are $\displaystyle \frac{(q-1)q}{(q-1)} \prod_{\substack{i \in [m] \\ a_{i} \neq b_{i}}} (q-1) q^{b_{i} - a_{i} - 1}$ lines}
\]
because we must first choose nonzero coefficients for $\vec{e}_{n}$ and, for $i \neq m+1$ with $a_{i} \neq b_{i}$, for each $\vec{e}_{i, r_{i}}$, then choose arbitrary coefficients for $\vec{e}_{m+1, 1}$ and for the $\vec{e}_{i, j}$ with $1 \le j < b_{i} - a_{i}$.  
\[
\text{In case 2:}
\qquad
\text{$b_{m+1} > a_{m+1} \ge 1$, and there are $\displaystyle \frac{(q-1)^{2} q^{b_{i} - a_{i}}}{(q-1)} \prod_{\substack{i \in [m] \\ a_{i} \neq b_{i}}} (q-1) q^{b_{i} - a_{i} - 1}$ lines.} 
\]
This count follows from a similar enumeration argument, with the adjustment in the $i = m+1$ case of having nonzero coefficients $\lambda_{i, r}$ and $\lambda_{n}$ and arbitrary coefficients $\lambda_{m+1, j}$.    
\[
\text{In case 3:}
\qquad
\text{$a_{m+1} = 1$, and there are $\displaystyle \frac{(q-1) q^{b_{m+1} - 1}}{(q-1)} \prod_{\substack{i \in [m] \\ a_{i} \neq b_{i}}} (q-1) q^{b_{i} - a_{i} - 1}$ lines.}
\]
This count also follows from the enumeration argument in the subregular case, with the adjustment that for $i = m+1$ we have $b_{m+1} - 1$ arbitrary coefficients $\lambda_{m+1, j}$.

Finally, we compute $\tilde{f}_{A}^{R}(q)$.  If $b_{m+1} = 1$, then $a_{m+1} = 1$, and we add cases 1 and 3.  If $b_{m+1} \neq 1$ and $a_{m+1} = 1$, then we add cases 2 and 3. 
If $b_{m+1} = a_{m+1}$, we take case 1 only.  
Otherwise, $b_{m+1} > a_{m+1} > 1$, and we take case 2 only.  
\end{proof}

\subsection{The subregular nilpotent case}
\label{sec:nilpotentpoincare}

In this subsection we solve the recurrence in Theorem~\ref{thm:CombinatorialPoincare} in the case that $m = 0$, so that $B = (b_{1}) = (n-1)$ and  $L$ has a single generalized eigenvalue $\gamma_{1}$. 
We take as our motivating application the subregular nilpotent operator
$$
N_{n}:= J_{n-1}(0)\oplus J_1 (0),
\qquad\text{which is our $L$ for $m = 0$, $b_{1} = n-1$, and $\gamma_{1} = 0$.}
$$
The corresponding $\Delta$-Hessenberg variety is the \emph{subregular Peterson variety}.

\begin{thm}\label{thm:Poinca}
If the subregular operator $L$ has a single generalized eigenvalue---in particular if $L = N_{n}$---then we have the formula
\[
\operatorname{Poin}\left(\hessSch(L;\Delta);t^{1/2}\right)=\left((n-1)t^{2} + 2t + 1\right)(t+1)^{n-3}.
\]
\end{thm}
\begin{proof}
We proceed by induction on $n$; the base case $n = 2$ is verified in Equation~\eqref{eq:Poincare_n=2_case}.  Writing $P_{(n-1)}^{S}(t) = \operatorname{Poin}\left(\hessSch(N_{n};\Delta);t^{1/2}\right)$ as in  Theorem~\ref{thm:CombinatorialPoincare}, we have
\[
P_{(n-1)}^{S}(t) 
=
t P_{(n-1)}^{R}(t)
+ 
t^{n-1} P_{(1)}^{R}(t) 
+
\sum_{a = 2}^{n-2}
(t-1) t^{n-a-1} P_{(a)}^{R}(t)
+
\sum_{a = 1}^{n-2}
t^{n-a-2} P_{(a)}^{S}(t).
\]
Now our inductive hypothesis gives $P_{(a)}^{S}(t) = (at^{2} + 2t + 1)(t+1)^{a-2}$ for $a < n-1$, and by~\eqref{eq:Poin_Pet_n} $P_{(a)}^{R}(t) = (t+1)^{a-1}$.  
We use this to combine terms, beginning with the ones containing $P^{R}_{(1)}$, $P^{R}_{(2)}$, and $P^{S}_{(1)}$:
\begin{align*}
\underbrace{t^{n-1}}_{t^{n-1} P_{(1)}^{R}(t) }
+
\underbrace{(t-1) t^{n-3} (t+1)}_{(t-1) t^{n-2-1} P_{(2)}^{R}(t)}
+
\underbrace{t^{n-3}(t+1)}_{t^{n-1-2} P_{(1)}^{S}(t)}
=
t^{n-3}\big(2 t^{2} + t\big).
\end{align*}
Now for each $a \in \{2, \ldots, n-3\}$, we have
\begin{align*}
t^{n-a-1}\big(a t^{2} + t\big)(t+1)^{a-2}
+
\underbrace{(t-1) t^{n-a-2} (t+1)^{a}}_{t^{n-a-2} P_{(a+1)}^{R}(t)}
+
\underbrace{t^{n-a-2} (at^{2} + 2t + 1) (t+1)^{a-2}}_{t^{n-a-2} P_{(a)}^{S}(t)}
\hspace{-30em}&\\
&=
t^{n-a-2}(t+1)^{a-2}\Big(
(a-1)t^{3} + t^{2}(t+1)
+
(t-1) (t+1)^{2}
+
(a-1)t^{2} + (t+1)^{2}
\Big) \\
&=
t^{n-a-1}(t+1)^{a-1}\big(
(a+1)t + 1
\big).
\end{align*}
Now using induction on $a$ to combine all terms except $t P_{(n-1)}^{R}(t)$ and $t^{0} P_{(n-2)}^{S}(t)$, we have
\begin{align*}
P_{(n-1)}^{S}(t) 
&=
\underbrace{t (t+1)^{n-2}}_{t P_{(n-1)}^{R}(t)}
+
\underbrace{((n-2)t^{2} + 2t + 1)(t+1)^{n-4}}_{t^{0} P_{(n-2)}^{S}(t)}
+ 
\underbrace{t^{2}(t+1)^{n-4}\big(
(n-2)t + 1
\big)}_{\text{combination of remaining terms}}
 \\
&=
(t+1)^{n-4}
\Big(
t (t+1)^{2}
+
(n-2)t^{2} + 2t + 1
+ 
t^{2}\big(
(n-2)t + 1
\big)\Big) \\
&=
(t+1)^{n-4}
\Big(
\big((n-1)t^{2} + 2t + 1\big)(t+1)
\Big).\qedhere
\end{align*}
\end{proof}

\subsection{The subregular semisimple case}
\label{sec:semisimplepoincare}

Parallel to the previous subsection, we now solve the recurrence in Theorem~\ref{thm:CombinatorialPoincare} in the case that $B = (1^{m})$, so that $L$ is a semisimple (diagonalizable) operator
\[
L
=
J_{1}(\gamma_{1})
\oplus
\cdots
\oplus
J_{1}(\gamma_{m})
\oplus
J_{1}(\gamma_{m+1})
\oplus
J_{1}(\gamma_{m+1}).
\]
The Poincar\'{e} polynomial of a regular semisimple $\Delta$-Hessenberg variety is the \emph{Eulerian polynomial} $A_{n}(t) = \sum_{k=0}^{n-1} A_{n, k} t^{k}$, where $A_{n, k}$ denotes an Eulerian number~\cite[\href{https://oeis.org/A173018}{A173018}]{OEIS}.  We prove a subregular analogue using the \emph{$2$-Eulerian polynomial} $A^{(2)}_{n}(t) = \sum_{k=0}^{n-2} A^{(2)}_{n, k} t^{k}$, where $A^{(2)}_{n, k}$ is a $2$-Eulerian number~\cite[\href{https://oeis.org/A144696}{A144696}]{OEIS}.  

\begin{thm}\label{thm:Poinca_semisimple}
If $L$ is a subregular semisimple operator and $n \ge 2$, then
\[
\operatorname{Poin}\left(\hessSch(L;\Delta);t^{1/2}\right)
=
(t+1)A^{(2)}_{n}(t).
\]
\end{thm}

The proof of Theorem~\ref{thm:Poinca_semisimple} is given at the end of the section.

\begin{eg}
We use Theorem~\ref{thm:Poinca_semisimple} to list the Poincar\'{e} polynomials for subregular semisimple $\Delta$-Hessenberg varieties for $2 \le n \le 7$:
\begin{align*}
\text{($n=2$):}\qquad& (1+t)(1) \\
\text{($n=3$):}\qquad& (1+t)(1+2 t) \\
\text{($n=4$):}\qquad& (1+t)\left(1+7 t+4 t^2\right) \\
\text{($n=5$):}\qquad& (1+t)\left(1+18 t+33 t^2+8 t^3\right) \\
\text{($n=6$):}\qquad& (1+t)\left(1+41 t+171 t^2+131 t^3+16 t^4\right) \\
\text{($n=7$):}\qquad& (1+t)\left(1+88 t+718 t^2+1208 t^3+473 t^4+32 t^5\right).
\end{align*}
\end{eg}

Before the proof, we discuss two recursive characterizations for Eulerian polynomials.  
First,~\cite[Chapitre II, Eq.~(8)]{FoataSchutzenberger} shows 
that both $A_{n}(t)$ and $A^{(2)}_{n}(t)$ are characterized by the functional equations
\begin{equation}
\label{eq:Euler_Char}
F_{n}(t)
=
\mathcal{L}_{n-1} \big( F_{n-1}(t)\big)
\qquad\text{for}\qquad
\mathcal{L}_{k} = (1 + k t) + t(1-t) \frac{d}{dt} \in \mathrm{End}_{\mathbb{Z}}(\mathbb{Z}[t]),
\end{equation}
with the initial values $A_{1}(t) = 1$ and $A^{(2)}_{2}(t) = 1$.  (We warn the reader that our $A_{n, k}^{(r)}$ are, in the notation of~\cite{FoataSchutzenberger}, expressed as $\frac{1}{r!} A_{n, n-r-k}^{(r)}$.)
We use this to obtain the following more involved recurrence.

\begin{lem}
\label{lem:2EulRecurrence}
For $n \ge 3$, the following identity on $1$- and $2$-Eulerian polynomials holds
\[
A^{(2)}_{n}(t)
=
t A^{(2)}_{n-1}(t)
+
\sum_{j = 1}^{n-2} 
(t-1)^{n-2-j} 
\left(
\binom{n-3}{j-1} A_{j+1}(t)
+
\binom{n-3}{j-2} A_{j+1}^{(2)}(t)
\right).
\]
\end{lem}
\begin{proof}
Proceed by induction on $n$, with base case $n=3$ given by $A^{(2)}_{3}(t) = 2t+1 = t A^{(2)}_{2}(t) + A_{2}(t)$.  
Now for $n > 3$, our inductive hypothesis gives that 
\begin{align*}
A^{(2)}_{n}(t)
&=
\mathcal{L}_{n-1}\big(A^{(2)}_{n-1}(t)\big) \\
&\hspace{-2em}=
\mathcal{L}_{n-1}\big( t A^{(2)}_{n-2}(t) \big)
+
\sum_{j = 1}^{n-3} 
\mathcal{L}_{n-1}
\left(
(t-1)^{n-3-j} 
\left( 
\binom{n-4}{j-1} 
A_{j+1}(t)
+
\binom{n-4}{j-2} 
A_{j+1}^{(2)}(t)
\right)
\right).
\end{align*}
Now we make the key observation that for any $f \in \mathbb{Z}[t]$ and $n, j \in \mathbb{Z}$ with $j \le n-2$,
\begin{align*}
\mathcal{L}_{n-1}\big((t-1)^{n-3-j} f\big)
&= (t-1)^{n-3-j} \Big(
(1+ (n-1)t) f
-
(n-3-j) t f
+
t(1-t) \frac{d}{dt} f \Big) \\
&= (t-1)^{n-3-j} 
\big(
\mathcal{L}_{j+1}(f)
+
t f
\big),
\end{align*}
which we apply to each summand above.  
A similar computation gives $\mathcal{L}_{n-1}\big( t A^{(2)}_{n-2}(t) \big) = t  \mathcal{L}_{n-2}\big( A^{(2)}_{n-2}(t) \big) + t A^{(2)}_{n-2}(t)$, so 
\begin{align*}
A^{(2)}_{n}(t)
&=
t A^{(2)}_{n-1}(t)
+
\sum_{j = 1}^{n-3} 
(t-1)^{n-3-j} 
\left( 
\binom{n-4}{j-1} 
A_{j+2}(t)
+
\binom{n-4}{j-2} 
A_{j+2}^{(2)}(t)
\right) \\
&\;\;
+ 
t A^{(2)}_{n-2}(t)
+
t
\sum_{j = 1}^{n-3} 
(t-1)^{n-3-j} 
\left( 
\binom{n-4}{j-1} 
A_{j+1}(t)
+
\binom{n-4}{j-2} 
A_{j+1}^{(2)}(t)
\right).
\end{align*}
Using our inductive hypothesis to remove an $A_{n-2}^{(2)}$ from the second line and then reindexing the first gives
\begin{align*}
A^{(2)}_{n}(t)
&=
(t+1) A^{(2)}_{n-1}(t)
+
\sum_{j = 2}^{n-2} 
(t-1)^{n-2-j} 
\left( 
\binom{n-4}{j-2} 
A_{j+1}(t)
+
\binom{n-4}{j-3} 
A_{j+1}^{(2)}(t)
\right) \\
&\qquad\qquad\qquad\quad
+ t
\sum_{j = 1}^{n-3} 
(t-1)^{n-2-j} 
\left( 
\binom{n-4}{j-1} 
A_{j+1}(t)
+
\binom{n-4}{j-2} 
A_{j+1}^{(2)}(t)
\right).
\end{align*}
Finally, use $\binom{n-4}{j-2} + \binom{n-4}{j-1} = \binom{n-3}{j-1}$ and $\binom{n-4}{j-3} + \binom{n-4}{j-2} = \binom{n-3}{j-2}$ to combine coefficients and obtain
\[
A^{(2)}_{n}(t)
=
t A^{(2)}_{n-1}(t)
+
\sum_{j = 1}^{n-2} 
(t-1)^{n-2-j} 
\left( 
\binom{n-3}{j-1} 
A_{j+1}(t)
+
\binom{n-3}{j-2} 
A_{j+1}^{(2)}(t)
\right). \qedhere
\]
\end{proof}

\begin{proof}[Proof of Theorem~\ref{thm:Poinca_semisimple}]
We apply Theorem~\ref{thm:CombinatorialPoincare} to  $P_{(1^{n-1})}^{S}(t) = \operatorname{Poin}\left(\hessSch(L;\Delta);t^{1/2}\right)$; the claim is verified in the $n=2$ case in Equation~\eqref{eq:Poincare_n=2_case}, and in general, we have $\mathcal{A} = [0, 1]^{n-2} \times \{1\}$, so the theorem states
\[
P^{S}_{(1^{n-1})}(t) 
=
\sum_{J \subseteq [n-2]} 
(t+1)(t-1)^{n-2-|J|} P_{ \delta_{J}}^{R}(t)
+
\sum_{J \subsetneq [n-2]}
(t-1)^{n-3-|J|} 
P_{\delta_{J}}^{S}(t).
\]
where $\delta_{J}$ is the unique element of $\mathcal{A}$ whose $i$th entry is $1$ if and only if $i  = n-1$ or $i \in J$.  
Now proceed by strong induction on $n$, under which the equation above becomes 
\[
P^{S}_{(1^{n-1})}(t) 
 = (t+1)\left(\sum_{j = 0}^{n-2} \binom{n-2}{j}
(t-1)^{n-2-j} 
A_{j+1}(t)
+
\sum_{j = 0}^{n-3}
\binom{n-2}{j}
(t-1)^{n-3-j} 
A^{(2)}_{j+2}(t)\right).
\]
We show that the parenthetical expression, which is $(t+1)^{-1} P^{S}_{(1^{n-1})}(t)$, is equal to $A_{n}^{(2)}$ by equating it with the right-hand side of Lemma~\ref{lem:2EulRecurrence}.  By our inductive hypothesis,
\begin{align*}
(t+1)^{-1} P^{S}_{(1^{n-1})}(t)  - (t-1) A_{n-1}^{(2)}(t)\hspace{-9em}& \\[2ex]
=&\sum_{j = 0}^{n-2} \binom{n-2}{j}
(t-1)^{n-2-j} 
A_{j+1}(t)
+
\sum_{j = 0}^{n-3}
\binom{n-2}{j}
(t-1)^{n-3-j} 
A^{(2)}_{j+2}(t) \\
&- \sum_{j = 0}^{n-3} \binom{n-3}{j}
(t-1)^{n-3-j} 
A_{j+1}(t)
-
\sum_{j = 0}^{n-4}
\binom{n-3}{j}
(t-1)^{n-4-j} 
A^{(2)}_{j+2}(t) \\[2ex]
=& A_{n-1}(t) + (n-2) A_{n-1}^{(2)}(t) \\
& + \sum_{j = 1}^{n-3} \binom{n-3}{j-1}
(t-1)^{n-3-j} 
A_{j+1}(t)
+
\sum_{j = 1}^{n-4}
\binom{n-3}{j-1}
(t-1)^{n-4-j} 
A^{(2)}_{j+2}(t)\\[2ex]
=& A_{n-1}^{(2)}(t) 
+ 
\sum_{j = 1}^{n-2} \binom{n-3}{j-1}
(t-1)^{n-3-j} 
A_{j+1}(t)
+
\sum_{j = 1}^{n-3}
\binom{n-3}{j-1}
(t-1)^{n-4-j} 
A^{(2)}_{j+2}(t).
\end{align*}
Adding $(t-1) A_{n-1}^{(2)}(t)$ to both sides of the equation and reindexing the second sum now gives the claim.
\end{proof}

\subsection{Comparison with Tymoczko's tableaux formula}
\label{sec:TymoczkoComparison}

In this subsection we consider Tymoczko's tableaux formula for $\mathrm{Poin}(\hess(L; \Delta); t^{1/2})$~\cite{tymoczko2006linear}. 
In particular, we identify the $b_{m+1} \times \prod_{i=1}^m (b_{i}+1)$-many tableaux that contribute to the leading coefficient in Theorem~\ref{thm:subregular_case_Poin}; we leave a more systematic comparison with our results as potential future work.  

\begin{defn}
A \emph{Tymoczko $\Delta$-multitableau} is a sequence $T_L = (T_{1}, T_{2}, \ldots, T_{m+1})$ of tableaux whose collective boxes are filled bijectively by $[n]$ and which moreover satisfy
\[
s \ge r-1 \qquad\text{for adjacent boxes}\qquad 
\ytableausetup{centertableaux,{boxsize=1.5 em}}
\ytableaushort{rs}
\qquad\text{in any $T_{i}$.}
\]
Say that $T_L$ is \emph{subregular} if $T_{1}, T_{2}, \ldots, T_{m}$ have one-row shapes $(b_1),(b_2),\ldots (b_m)$ and $T_{m+1}$ has shape $(b_{m+1}, 1)$.
\end{defn}

\begin{eg}
The set of all Tymoczko $\Delta$-multitableaux of shapes $(3), (2), (2, 1)$ is:
\[
\left\{\left(\,
\begin{ytableau}
a_4 & a_5 &a_6
\end{ytableau},\,
\begin{ytableau}
a_7 & a_8
\end{ytableau},\,
\begin{ytableau}
a_1 & a_2 \\a_3
\end{ytableau}
\,\right)
\;\middle|\;
\!\!
\begin{array}{c}
\text{distinct $a_{i} \in [8]$ with $a_{2} \ge a_{1}-1$, } \\
\text{$a_{5} \ge a_{4}-1$, $a_{6} \ge a_{5} - 1$, and $a_{8} \ge a_{7}-1$}
\end{array}
\!\!
\right\}.
\]
\end{eg}

An \emph{inversion pair} in a Tymoczko $\Delta$-multitableau $T_L$ is a pair of entries $(r_i, r_j)$ with $r_i > r_j$ such that either
\begin{enumerate}
    \item $r_{i}$ and $r_{j}$ belong to the same tableau of $T_{L}$, the box with $r_{i}$ is either below (in the same column) or left (in any row) of the box containing $r_{j}$, and if there is a box immediately to the right of $r_j$, then denoting it by $r_k$ we have $r_i \leq r_k+1$, or
    
    \item the tableau containing $r_j$ precedes the one containing $r_i$, so that the two are in different tableaux, and $r_i = r_{j}+1$.
\end{enumerate}
Let
\[
\mathrm{inv}(T_L) = \#\{\text{inversion pairs in $T_{L}$}\}.
\]

A special case of~\cite[Theorem 7.1]{tymoczko2006linear} states that for the subregular operator $L$ as in Construction~\ref{subregular_construction}, the Poincar\'{e} polynomial of $\hessSch(L;\Delta)$ is given by
\begin{equation}\label{eq:poin_tymoczko_formula}
\operatorname{Poin}\left(\hessSch(L;\Delta);q^{1/2} \right)= \sum_{T_L} q^{\mathrm{inv}(T_L)},    
\end{equation}
summing over all subregular Tymoczko multitableaux of shape $(b_{1}), (b_{2}), \ldots, (b_{m}), (b_{m+1}, 1)$.  
In particular the number of maximal dimensional components equals the number of multitableaux that realize the maximal value of $\mathrm{inv}$. 
By comparing formula (\ref{eq:poin_tymoczko_formula}) to our Theorems \ref{thm:introthm1}, \ref{thm:Poinca}, and \ref{thm:Poinca_semisimple}, we have the following combinatorial result.
\begin{cor}\label{cor:number_of_max_tableaux}
The maximal number of inversion pairs in a subregular Tymoczko $\Delta$-multitableaux is $n-1$. 
For a fixed sequence of shapes $(b_{1}), (b_{2}), \ldots, (b_{m}), (b_{m+1}, 1)$,  
there are exactly $b_{m+1} \times \prod_{i=1}^m (b_{i}+1)$ multitableaux of the fixed shape realizing this maximum. 
\end{cor}

We now construct all of the $\mathrm{inv}$-maximizing subregular Tymoczko $\Delta$-multitableaux for fixed shapes $(b_{1}), (b_{2}), \ldots, (b_{m}), (b_{m+1}, 1)$.  As in previous sections we write 
\[
\mathcal{A} = 
[0, b_{1}]
\times 
[0, b_{2}]
\times
\cdots
\times
[0, b_{m}]
\times
[1, b_{m+1}],
\qquad\text{where $[r, s] = \{r, r+1, \ldots, s\}$.}
\] 

\begin{const}\label{const:maxi_tableaux}
For $A \in \mathcal{A}$, construct a Tymoczko multitableau $T_{A} = (T_{1}, \ldots, T_{m+1})$ with shapes $(b_{1}), \ldots, (b_{m}), (b_{m+1}, 1)$ as follows:
\begin{enumerate}
    \item first, place $a_{1}, \ldots, 2, 1$ in the first row of $T_{1}$, $a_{1}+a_{2}, \ldots, a_{1}+1$ in $T_{2}$, and so on, placing the smallest $a_{i}$ unused numbers from $[n]$ into the first row of $T_{i}$ in decreasing order;

    \item second, fill each of $T_{1}, T_{2}, \ldots, T_{m+1}$ with the remaining $n - |A|$ letters, placing the smallest $b_i-a_i$ unused numbers in the first row of $T_{i}$ from left to right in decreasing order.  Then place $n$ in the second row of $T_{m+1}$. 
    
\end{enumerate}
\end{const}

\begin{eg}
\ytableausetup{centertableaux,{boxsize=1 em}}
The twelve subregular Tymoczko $\Delta$-multitableau of shapes $(2), (1), (2, 1)$ in Construction~\ref{const:maxi_tableaux} are
\[
\underbrace{
\left(\,
\ytableaushort{21},\,
\ytableaushort{3},\,
\ytableaushort{54,6}\,
\right)}_{T_{(2,1,2)}},
\quad
\underbrace{
\left(\,
\ytableaushort{15},\,
\ytableaushort{2},\,
\ytableaushort{43,6}\,
\right)}_{T_{(1,1,2)}},
\quad
\underbrace{
\left(\,
\ytableaushort{54},\,
\ytableaushort{1},\,
\ytableaushort{32,6}\,
\right)}_{T_{(0,1,2)}},
\quad
\underbrace{
\left(\,
\ytableaushort{21},\,
\ytableaushort{5},\,
\ytableaushort{43,6}\,
\right)}_{T_{(2,0,2)}}, 
\]
\[
\underbrace{
\left(\,
\ytableaushort{14},\,
\ytableaushort{5},\,
\ytableaushort{32,6}\,
\right)}_{T_{(1,0,2)}},
\quad
\underbrace{
\left(\,
\ytableaushort{43},\,
\ytableaushort{5},\,
\ytableaushort{21,6}\,
\right)}_{T_{(0,0,2)}},
\quad
\underbrace{
\left(\,
\ytableaushort{21},\,
\ytableaushort{3},\,
\ytableaushort{45,6}\,
\right)}_{T_{(2,1,1)}},
\quad
\underbrace{
\left(\,
\ytableaushort{14},\,
\ytableaushort{2},\,
\ytableaushort{35,6}\,
\right)}_{T_{(1,1,1)}},
\]
\[
\underbrace{
\left(\,
\ytableaushort{43},\,
\ytableaushort{1},\,
\ytableaushort{25,6}\,
\right)}_{T_{(0,1,1)}},
\quad
\underbrace{
\left(\,
\ytableaushort{21},\,
\ytableaushort{4},\,
\ytableaushort{35,6}\,
\right)}_{T_{(2,0,1)}},
\quad
\underbrace{
\left(\,
\ytableaushort{13},\,
\ytableaushort{4},\,
\ytableaushort{25,6}\,
\right)}_{T_{(1,0,1)}},
\quad 
\underbrace{
\left(\,
\ytableaushort{32},\,
\ytableaushort{4},\,
\ytableaushort{15,6}\,
\right)}_{T_{(0,0,1)}}.
\]
\end{eg}

\begin{prop}
The subregular Tymoczko $\Delta$-multitableaux in Construction \ref{const:maxi_tableaux} realize the maximal $\Delta$ inversion number $(n-1)$; this is the complete maximizing set.
\end{prop}
\begin{proof}
Since Construction~\ref{const:maxi_tableaux} produces $b_{m+1} \times \prod_{i=1}^m (b_{i}+1)$-many multiableaux, it suffices to exhibit $n-1 = b_{1} + \cdots + b_{m+1}$ inversion pairs in each $T_{A} = (T_{ 1}, T_{2}, \ldots, T_{ m+1})$.  
We do so by finding $b_{i}$-many inversion pairs $(r, s)$ with smaller element $\min\{r, s\}$ in $T_{i}$ for each $i$.

First, for $i \le m$, we must have
\[
\ytableausetup{centertableaux,{boxsize=1.5 em}}
T_{i} = \ytableaushort{{r_{1}}{r_{2}}\cdots{r_{a_{i}}}{s_{1}}{s_{2}}\cdots{s_{c_{i}}}},
\qquad\text{for $c_{i} = b_{i}-a_{i}$},
\]
so that $r_{i} = r_{1} - i + 1$, $s_{i} = s_{1} - i + 1$, and $s_{1} > r_{1}$.  
(If $a_{i} =0$ or $a_{i}=b_{i}$, the diagram is not quite right, in that $r_{1}$ or $s_{1}$ will not appear.)  
Then the pairs $(r_{j}, r_{a_{i}})$ for $j < a_{i}$ and $(s_{j}, s_{c_{i}})$ for $j < c_{i}$ are inversion pairs.  
Furthermore, by construction $r_{1}+1$ and $s_{1}+1$ appear in a later tableau, giving two additional inversion pairs $(r_{1}+1, r_{1})$ and $(s_{1}+1, s_{1})$.  
Therefore $T_{i}$ contributes at least $b_{i}$-many inversion pairs.  

Next suppose that 
\[
\ytableausetup{centertableaux,{boxsize=2.1 em}}
T_{m+1} = \ytableaushort{{r_{1}}{r_{2}}\cdots{\scriptscriptstyle r_{a_{m+1}}}{s_{1}}{s_{2}}\cdots{\scriptscriptstyle s_{c_{m+1}}}, n},
\qquad\text{for $c_{i} = b_{i}-a_{i}$},
\]
where again $r_{i} = r_{1} - i + 1$, $s_{i} = s_{1} - i + 1$, and $s_{1} > r_{1}$.  
The pairs $(r_{j}, r_{a_{i}})$ for $j < a_{i}$ and $(s_{j}, s_{c_{i}})$ for $j < c_{i}$ are inversion pairs.  
Since $a_{m+1} \ge 1$, if $a_{m+1} < b_{m+1}$ then this gives  $b_{m+1}-2$ inversion pairs, and if $a_{m+1} = b_{m+1}$ then this gives  $b_{m+1}-1$ inversion pairs.  
Now we observe that the pair consisting of $n$ and the final box in the first row of $T_{A, m+1}$ is always an inversion pair, while the pair of $n$ and the second-to-last box is an inversion pair only if $n-1$ occupies the final box in  the first row of $T_{m+1}$.  Since $n-1$ occupies the final box whenever $a_{m+1} < b_{m+1}$ by construction, we have found $b_{m+1}$-many inversion pairs in $T_{m+1}$.  
\end{proof}

\section{Describing the irreducible components}\label{SSec32}

In this section, we explicitly describe the components of $\hess(L; \Delta)$ and their cohomology classes.  
Tymoczko~\cite{tymoczko2006linear} shows that the components are the closures of intersections of $\hess(L; \Delta)$ with suitably chosen Schubert cells.  
We go further, giving a construction of the components as the scheme-theoretic intersections of $\hess(L; \Delta)$ with Schubert varieties. In the semisimple case, our construction of these components agrees with Insko and Precup's construction in \cite{insko2019singular}.

We begin by defining the schemes that we will later show are components.  
Recall the choices of $(b_{1}, \ldots, b_{m}, b_{m+1})$ and $L$ from Construction~\ref{subregular_construction}, and let 
\[
\mathcal{A} = 
[0, b_{1}]
\times 
[0, b_{2}]
\times
\cdots
\times
[0, b_{m}]
\times
[1, b_{m+1}],
\qquad\text{where $[r, s] = \{r, r+1, \ldots, s\}$.}
\]
Note that there are $b_{m+1} \times \prod_{i=1}^m (b_{i}+1)$-many elements of $\mathcal{A}$.  

\begin{defn}
For each $A \in \mathcal{A}$, let $E^{(A)}_{\bullet} \in G/B$ be the flag given by the permutation of the standard basis in which:
\begin{itemize}
\item the standard basis vectors $\{\vec{e}_{i, j} \;|\; 1 \le j \le a_{i}, 1 \le i \le m+1\}$ appear first, in the usual order,

\item next is $\vec{e}_{n}$, 

\item the remaining $(b_{m+1} - a_{m+1})$ generalized $\gamma_{m+1}$-eigenvectors $\vec{e}_{m+1, b_{m+1}+1}, \ldots, \vec{e}_{m+1, b_{m+1}}$ appear next, and 

\item the remaining standard basis vectors appear last, in the usual order.  

\end{itemize}
\end{defn}

Furthermore, for each $k \in \{0, \ldots, n-1\}$, let $w_k$ be the permutation in one-line notation
\[
[k+1, k-1, \ldots, 2, 1, n, \ldots, k+2, k] \in S_{n}.
\]
Notice $w_{k} = s_{k} w^{k}_{0}$, where $w^{k}_{0}$ is the longest element in the stabilizer subgroup $S_{k, n-k} \subseteq S_{n}$ of $[k]$.  For example, $w_3\in S_5$ is the permutation
$
[4,2,1,5,3].
$
We can write $w_3=s_3w_0^3$ where $w_0^3 \in S_{5}$ is the permutation $
[3,2,1,5,4].
$
\begin{defn}
\label{def:components_CK}
If $A \in \mathcal{A}$ has $|A| = k$, we define $C_{A}$ to be the scheme-theoretic intersection of $\hess(L; \Delta)$ and $X^{w_{k}}(E^{(A)}_{\bullet})$.  
\end{defn}
Since the essential set $\mathrm{Ess}(w_{k}) $ is $ \{(k-1, k), (k+1, k)\}$, we have the following immediately.
\begin{lem}
\label{lem:essential_conditions}
     The set of closed points of $C_{A}$ is
\begin{equation}
\label{eq:component_points}
\{
F_{\bullet} \in \hess(L; \Delta) 
\;|\;
E^{(A)}_{k-1} \subseteq F_{k} \subseteq E^{(A)}_{k+1}
\}.
\end{equation}
\end{lem}

Later, we show that $C_A$ is reduced and hence an irreducible component of $\hessSch(L;\Delta)$. This requires analyzing the defining intersection of $C_A$ in detail. We first make a simpler observation.

\begin{thm}
\label{thm:componentclass}
Let $A \in \mathcal{A}$ and $k = \sum_{i=1}^{m+1} a_{i}$.  
Then $\dim(C_{A}) = n-1$, the cohomology class of $C_{A}$ depends only on $k$, and it is given explicitly by 
\[
[C_A] = \left( \prod_{\substack{1 \le i < j \le k \\ j \neq i+1}}  (x_{i} - x_{j}) \right) \left( \prod_{\substack{k+1 \le i < j \le n \\ j \neq i+1}} (x_{i} - x_{j})  \right) \mathfrak{S}_{\omega_{0}w_{k}}  \in H^{\bullet}(\fl).
\]
Furthermore, $C_{A}$ is Cohen--Macaulay.
\end{thm}

Before proving the theorem, we give an example and a lemma.  
\begin{eg}
If $n = 6$, $m = 2$, $(b_{1}, b_{2}) = (3, 2)$, and $k = 3$, then
\begin{align*}
[C_{(2, 1)}] = [C_{(1, 2)}] &= (x_{1} - x_{3})(x_{4} - x_{6}) \mathfrak{S}_{356124} \\
&= (x_{1} - x_{3})(x_{4} - x_{6}) (x_1^3x_2^3x_3^2 + x_1^3x_2^2x_3^3 + x_1^2x_2^3x_3^3).
\end{align*}
\end{eg}

\begin{lem}
\label{lem:Xwk_subset_H0}
    Fix $k \in \{1, \ldots, n-1\}$ and let $J' = \{(i, j) \;|\; \text{$i < j \le k$ or $k < i < j$}\}$.
     If $A \in \mathcal{A}$ and $k = \sum_{i=1}^{m+1} a_{i}$, then $X^{w_{k}}(E^{(A)}_{\bullet}) \subseteq \hessSch(L; J')$.
\end{lem}
\begin{proof}
Let $h$ be the Hessenberg function of $J'$, so that $h(i) = k$ if $i \le k$ and $h(i) = n$ otherwise.  
We show that each $F_\bullet \in X^{w_{k}}(E^{(A)}_{\bullet})$ is contained in $\hessSch(L; J')$ by proving that $L(F_i) \subseteq F_{h(i)}$ for all $i$; for our chosen $h$ this claim reduces to proving that $L(F_k)\subseteq F_k$.

Since $F_\bullet \in X^{w_{k}}(E^{(A)}_{\bullet})$, it satisfies $E^{(A)}_{k-1} \subseteq F_{k} \subseteq E^{(A)}_{k+1}$. By the fact that $\dim F_k=k$, we can write
\[
F_k = E^{(A)}_{k-1} \oplus \langle \zeta \vec{e}_{m+1, a_{m+1}} +\epsilon\vec{e}_n \rangle
\qquad\text{for $\epsilon, \zeta \in \mathbb{C}$ not both $0$}.
\]
Now notice that $L( E^{(A)}_{k-1} )\subseteq  E^{(A)}_{k-1} \subseteq F_k$, and moreover
\[
(L - \gamma_{m+1}) \big( \langle \zeta \vec{e}_{m+1,a_{m+1}} +\epsilon \vec{e}_n \rangle\big) =\begin{cases}
    0 & \text{if $a_{m+1}=1$, }\\
    \langle \vec {e}_{m+1,a_{m+1}-1}  \rangle & \text{otherwise.}
\end{cases}
\]
Both cases imply that $L\big(\langle \zeta \vec{e}_{m+1,a_{m+1}} +\epsilon \vec{e}_n \rangle\big) \subseteq F_k$ and therefore $L(F_k)\subseteq F_k$.
\end{proof}

\begin{proof}[Proof of Theorem~\ref{thm:componentclass}]
We imitate the proof of Theorem~\ref{thm:hessclass}.  Let $J$ be the coideal $J = J' \cup \{(k, k+1)\}$ for $J'$ as in Lemma~\ref{lem:Xwk_subset_H0}.  
Notice $\Delta \subseteq J$, $J\setminus \Delta$ is the set
\[
\{(i,j) \;|\; 1 \le i < j \le k,j \neq i+1 \text{ or }k+1 \le i < j \le n, j \neq i+1\},
\]
and $|J \setminus \Delta|= \binom{n-1}{2} - k(n-k) + 1$.

Let $\ell = \binom{n-1}{2} - k(n-k) + 1$. We can construct and fix (since the construction is not necessarily unique) a length $\ell$ chain of coideals 
\[
J = I_{0} \supseteq I_{1} \supseteq \cdots \supseteq I_{\ell} = \Delta
\qquad\text{such that $|I_{d-1} \setminus I_{d}| = 1$ for all $d \in \{1, \ldots, \ell \}$}.
\]
Further, for each $d \in  \{0, 1, \ldots, \ell \}$, let
\[
Y_{d} \coloneq X^{w_{k}}(E^{(A)}_{\bullet}) \cap \hessSch(L; I_{d}).
\]
Lemma~\ref{lem:Xwk_subset_H0} implues that $X^{w_{k}}(E^{(A)}_{\bullet}) \subseteq \hessSch(L; J') \subseteq\hessSch(L;J)$, so $Y_0=X^{w_{k}}(E^{(A)}_{\bullet})$. Also,  $Y_{\ell} = C_{A}$ by the definition of $C_A$.
Now, each $Y_{d}$ is the  zero scheme in $Y_{d-1}$ of the section $\sigma_{L, d}'$ from the proof of Theorem~\ref{thm:hessclass}, hence we have the inequality $ \dim(Y_{d-1}) -\dim(Y_{d}) \le 1$.  Therefore,
\begin{align*}
\dim(C_{A}) 
&= \dim(Y_{0}) - \#\{d\in [\ell] \;|\; \dim(Y_{d}) = \dim(Y_{d-1}) - 1\} \\[1ex]
&= \binom{k}{2}+\binom{n-k}{2}+1 - \#\{d\in [\ell] \;|\; \dim(Y_{d}) = \dim(Y_{d-1}) - 1\} \ge n-1.
\end{align*}
On the other hand, $\dim(C_{A}) \leq\dim(\hessSch(L; \Delta))=n-1$, so $\dim(C_{A}) = n-1$, proving the first claim.  

Moreover, since $\dim(C_{A}) = n-1$, we have
\[
\#\{d\in [\ell] \;|\; \dim(Y_{d}) = \dim(Y_{d-1}) - 1\} =\ell.
\]
This fact implies $\dim(Y_{d}) = \dim(Y_{d-1}) - 1$ for all $d$. Now, for every $d\in [\ell]$, let $(i_{d}, j_{d})$ be the single element in  $I_{d-1} \setminus I_{d}$. Then 
\[
[Y_d]=(x_{i_d}-x_{j_d})[Y_{d-1}].
\]
By induction on the chain of coideals, we have
\begin{align*}
   [C_A]=[Y_\ell]&=\left(\prod_{d=1}^\ell(x_{i_d}-x_{j_d})\right)\cdot [Y_0]
   \\&
   =\left(\prod_{(i,j)\in \Delta \setminus J}(x_i-x_j)\right)\cdot [X^{w_k}(E^{(A)}_{\bullet})]
   \\&=\left( \prod_{\substack{1 \le i < j \le k \\ j \neq i+1}}  (x_{i} - x_{j}) \right) \left( \prod_{\substack{k+1 \le i < j \le n \\ j \neq i+1}} (x_{i} - x_{j})  \right) \mathfrak{S}_{\omega_{0}w_{k}}
\end{align*}
which is the desired formula for $[C_{A}]$.

Finally, to show that $C_{A}$ is Cohen--Macaulay, we note that $C_A$ has codimension $\ell$ in $X^{w_k}(E^{(A)}_\bullet)$ and is locally cut out from $X^{w_k}(E^{(A)}_\bullet)$ by $\ell$ equations.  Since the Schubert variety $X^{w_k}(E^{(A)}_\bullet)$ is known to be Cohen--Macaulay~\cite{ramanathan1985schubert}, these $\ell$ equations are a regular sequence, and hence $C_A$ is also Cohen--Macaulay.
\end{proof}

We now want to restate Lemma~\ref{lem:essential_conditions} without referring to the full flag $E_{\bullet}^{(A)}$.   
For each $A \in \mathcal{A}$, let
\[
U(A) = \mathbb{C}\operatorname{-span}\big(\{\vec{e}_{n}\} \cup \{\vec{e}_{i, j} \;|\; \text{$1\leq i\leq m+1$ and  $j\leq a_i$}\}\big).
\]
Notice that if $k = \sum a_{i}$, then $U(A) = E^{(A)}_{k+1}$ and the proof of  Lemma~\ref{lem:Xwk_subset_H0} shows that $(L-\gamma_{m+1})U(A) = E^{(A)}_{k-1}$.  Therefore Equation~\eqref{eq:component_points} defines the closed points of $C_{A}$ to be the flags $F_\bullet$ with $(L-\gamma_{m+1})U(A) \subseteq F_{\bullet} \subseteq U(A)$.

\begin{eg}
Let $n = 9$, $m = 1$,  $(b_{1}, b_{2}) = (4, 4)$, and $A = (3, 2)$, and write $\gamma = \gamma_{1}$ and $\delta = \gamma_{2}$.  Then
\begin{multline*}
U(A) = \mathbb{C}\operatorname{-span}\{
\vec{e}_{1, 1}, \vec{e}_{1, 2}, \vec{e}_{1, 3}, \vec{e}_{2, 1}, \vec{e}_{2, 2}, \vec{e}_{9}
\} \\
\subseteq \mathbb{C}\operatorname{-span}\{
\vec{e}_{1, 1}, \vec{e}_{1, 2}, \vec{e}_{1, 3}, \vec{e}_{1, 4}, \vec{e}_{2, 1}, \vec{e}_{2, 2}, \vec{e}_{2, 3}, \vec{e}_{2, 4}, \vec{e}_{9}
\}.
\end{multline*}
Moreover, $\dim(U(A)) = 6$, $LU \subseteq U$, and $L|_{U(A)} = J_{3}(\gamma) \oplus J_{2}(\delta) \oplus J_{1}(\delta)$.
\end{eg}

We digress to give an alternative characterization of the spaces $U(A)$ for $A \in \mathcal{A}$.  Say that a subspace $U \subseteq \mathbb{C}^{n}$ is \emph{subregular $L$-stable} if $LU \subseteq U$ and $L|_{U}$ is a subregular operator. 

\begin{prop}
\label{prop:subspace_bijection}
The map $A \mapsto U(A)$ is a bijection from $\mathcal{A}$ to the set of subregular $L$-stable subspaces $U \subseteq \mathbb{C}^{n}$, with inverse map
\[
U \mapsto
\Big( 
\operatorname{nullity}\big((L|_{U} - \gamma_{1})^{n}\big), 
\ldots,
\operatorname{nullity}\big((L|_{U} - \gamma_{m})^{n}\big), 
\operatorname{nullity}\big((L|_{U} - \gamma_{m+1})^{n}\big) - 1
\Big) \in \mathcal{A}.
\]
\end{prop}
\begin{proof}
Every subregular $L$-stable subspace contains $\ker(L - \gamma_{m+1})$, so $\operatorname{nullity}(L|_{U} - \gamma_{m+1})^{n} \ge 2$, and therefore the given inverse map is well-defined.  
Also, one can directly verify that $U(A)$ maps to $A$ under the given inverse.  
Finally, let $U$ be a subregular $L$-stable subspace that maps to $A$ under the given inverse map.  
Then $U$ is the sum of its generalized $L|_{U}$-eigenspaces, which are $\ker\big((L|_{U} - \gamma_{i})^{n}\big) \subseteq \ker\big((L - \gamma_{i})^{a_{i}}\big) \subseteq U(A)$ for $i \in \{1, \ldots, m\}$ and 
$\ker\big((L|_{U} - \gamma_{m+1})^{n}\big) \subseteq \ker\big((L - \gamma_{m+1})^{a_{m+1}}\big) \subseteq U(A)$.  
Therefore $U \subseteq U(A)$, but also $\dim(U) = 1 + \sum_{i = 1}^{m+1} a_{i} = \dim(U(A))$, so $U = U(A)$.  
\end{proof}

\begin{thm}
\label{thm:components_are_components}
The components of $\hess(L; \Delta)$ are $C_{A}$ for $A \in \mathcal{A}$. In particular, each $C_{A}$ is reduced and irreducible.
\end{thm}
\begin{proof}
Recall that Theorem~\ref{thm:introthm1} proves that $\hess(L; \Delta)$ is equidimensional with $|\mathcal{A}|$-many components.  
Since there are $|\mathcal{A}|$-many of the $C_{A}$ and $\dim(C_A)=n-1$, we can prove they are the components by showing $C_{A} \not\subseteq C_{B}$ for distinct $A, B \in \mathcal{A}$.  
To this end we construct a flag $F_{\bullet} \in C_{A} \setminus \left(\bigcup_{B \neq A} C_{B}\right)$ for $A = (a_{1}, \ldots, a_{m+1}) \in \mathcal{A}$.  Let
\[
\vec{v} = \vec{e}_{n} + \sum_{\substack{j=1 \\ a_{j} \neq 0}}^{m+1} \vec{e}_{j, a_{j}}
\qquad\text{and}\qquad
\vec{w} = \vec{e}_n + \vec{e}_{m+1,b_{m+1}} + \sum_{j=1}^{m} \vec{e}_{j,b_j},
\]
so that $\{\vec{v}, L \vec{v}, \ldots, L^{k-1} \vec{v}\}$ is linearly independent and spans a subspace of $U(A)$, and moreover $\{\vec{w}, L\vec{w}, \ldots, L^{n-k-1}\vec{w}\}$ is linearly independent modulo this subspace.  
Now let $F_{\bullet}$ be the flag for the ordered basis $\vec{v}, L \vec{v}, \ldots, L^{k-1} \vec{v}, \vec{w}, L\vec{w}, \ldots, L^{n-k-1}\vec{w}$, so that 
\[
F_i
=
\begin{cases}
\langle \vec{v}, L\vec{v},\ldots,L^{i-1} \vec{v} \rangle & \text{if $i \in \{1, 2, \ldots, k\}$, and} \\
F_k + \langle \vec{w}, L\vec{w}, \ldots, L^{i-k-1}\vec{w}\rangle & \text{if $i \in \{k+1, \ldots, n\}$.}
\end{cases}
\]
By Lemma~\ref{lem:subregular_case} we have $L F_{k} = F_{k}$, and by definition $LF_{i} \subseteq F_{i+1}$ for all $i\neq k$, so $F_{\bullet} \in \hess(L; \Delta)$.  
We can therefore prove that $F_{\bullet} \in C_{A}$ by showing that $U(A) \supseteq F_{k} \supseteq (L-\gamma_{m+1})U(A)$.  
The first containment follows as $\vec{v} \in U(A)$ and $U(A)$ is $L$-stable.  
For the second, we first note that, as $F_{k}, \ker(L-\gamma_{m+1}) \subseteq U(A)$ and $\dim(F_{k} \cap \ker(L-\gamma_{m+1})) = 1$, dimension consideration shows that $ U(A) = F_{k} + \ker(L-\gamma_{m+1})$.  
Therefore $(L-\gamma_{m+1})U(A) = (L-\gamma_{m+1})F_{k} \subseteq LF_{k} + F_{k} = F_{k}$.

Now suppose $V = U(B)$ is a subregular $L$-stable subspace for $B\neq A$; we show $F_\bullet \not\in C_B$.  
Let $k' = |B|$.  
If $U(A) \not\subseteq V$, then  it must be the case that $\vec{v} \not\in V$, so $F_{k'} \not\subseteq V$.
On the other hand, if $U(A) \subsetneq V$, then $k' = |B| > |A| = k$, so $(L-\gamma_{m+1})F_{k'} \not\subseteq F_{k'}$, and therefore $(L-\gamma_{m+1})V \not\subseteq F_{k'}$.

Finally, since $C_{A}$ is Cohen--Macaulay by Theorem~\ref{thm:componentclass} and hence equidimensional, it follows that $C_{A}$ is reduced if it is generically reduced, which we prove in Lemma~\ref{lem:ck_is_reduced}.
\end{proof}

\begin{lem}
\label{lem:ck_is_reduced}
For all $A \in \mathcal{A}$, the scheme $C_{A} = \hess(L; \Delta) \cap X^{w_{k}}(E^{(A)})$ is generically reduced.
\end{lem}

In order to assist the reader, we have included a detailed computation which follows the outline of the proof in Example~\ref{eg:reduced_computation}.  

\begin{proof}
We will write, in explicit coordinates, the ideal for the intersection of $\hess(L; \Delta)$ with the Schubert cell $X_\circ^{w_{k}}(E^{(A)}_\bullet)$, which is an open subset of $C_{A}$.  
Let $w_{A} \in S_{n}$ be the permutation which takes the standard coordinate flag to $E^{(A)}_{\bullet}$.  
Then the map $\pi:G\rightarrow G/B$ has a partial section 
\[
\rho:
X_\circ^{w_{k}}(E^{(A)}_\bullet)\rightarrow
\left\{w_{A} M w_{k}\in G \;\middle|\; \begin{array}{c} \text{$M \in G$ is unipotent upper triangular with  } \\ 
 \text{$M_{i, j} = 0$ for all $i<j$ with $w_{k}^{-1}(i) < w_{k}^{-1}(j)$}
\end{array}\right\} \subseteq G.
\]
The Hessenberg scheme $\hessSch(L; \Delta)$ is, by definition, the zero scheme of the section $\sigma_{L}$ of the vector bundle $\mathcal{V}$ from Section~\ref{section:HessPrelims}.  
Therefore $\rho(\hessSch(L; \Delta) \cap X_\circ^{w_k}(E^{(A)}_\bullet))$ is the zero scheme of  $\sigma_{L} \circ \pi$ on the image of $\rho$.  

Now let $z_{i, j}$ denote the $w_{A}(i), w_{k}^{-1}(j)$-coordinate function on the image of $\rho$, so that $z_{i, j}$ extracts $M_{i, j}$ from $w_{A} M w_{k}$.  The coordinate ring of $\rho(X_\circ^{w_{k}}(E^{(A)}_\bullet))$ is the polynomial ring
\[
S_{k} = \mathbb{C}\big[z_{i, j} \;\big|\; \text{$i < j$ and $w_{k}^{-1}(i) > w_{k}^{-1}(j)$}\big].
\]
Moreover, if we let $Z$ be the matrix defined by
\[
Z_{i, j} = \begin{cases}
z_{i, j} & \text{if $i < j$ and $w_{k}^{-1}(i) > w_{k}^{-1}(j)$,} \\
\delta_{i, j} & \text{otherwise,}
\end{cases}
\]
then the preceding discussion shows that $C_{A}$ is locally defined by the ideal
\[
I_{k} = \langle \pi_{p, q}\big( (w_{A} Z w_{k})^{-1} L (w_{A} Z w_{k}) \big) \;|\; \text{$1 \le q \le p \le n$, $p \neq q+1$} \rangle \subseteq S_{k}.
\]  

Our aim now is to show that, with respect to the \textit{lexicographic} term order induced by $z_{i, j} \succ z_{r, s}$ if $j-i > s-r$ or if $j-i = s-r$ and $j > s$, the initial ideal $\mathrm{in}_{\succ}(I_{k}) = \langle z_{i, j} \;|\; (i, j) \in \mathcal{J} \rangle$ for a certain subset $\mathcal{J}$.  
This would imply immediately that $\rho(\hessSch(L; \Delta) \cap X_\circ^{w_k}(E^{(A)}_\bullet))$ is the graph of a function and that $S_{k}/I_{k} \cong \mathbb{C}[z_{i, j} \;|\; (i, j) \notin \mathcal{J}]$, completing the proof.

Now let $L^{(A)} = w_{A}^{-1} L w_{A}$, which has a $k \oplus 1 \oplus (n-k-1)$ block decomposition as
\[
L^{(A)} = \left( \!\! \begin{array}{c|c|c} 
T & 0 & R \\ \hline
0 & \gamma_{m+1} & 0 \\ \hline
0 & 0 & B
\end{array} \!\! \right)
\quad\text{with}\quad
\begin{array}{l}
T = J_{a_{1}}(\gamma_{1}) \oplus \cdots \oplus J_{a_{m}}(\gamma_{m}) \oplus J_{a_{m+1}}(\gamma_{m+1}),  \\[1ex]
B = J_{b_{m+1}-a_{m+1}}(\gamma_{m+1}) \oplus J_{b_{1}-a_{1}}(\gamma_{1}) \oplus \cdots \oplus J_{b_{m}-a_{m}}(\gamma_{m}), \\[1ex]
\text{and} \quad R \in \mathrm{Mat}_{k, n-k-1}(\mathbb{C}).
\end{array}
\]
Let 
\[
f_{r, u}
=
(Z^{-1} L^{(A)} Z)_{r, u}
=
\pi_{w^{-1}_{k}(r), w_{k}^{-1}(u)}\big( (w_{A} Z w_{k})^{-1} L (w_{A} Z w_{k}) \big) .
\]
Each of $Z$, $L^{(A)}$, and $Z^{-1}$ is upper-triangular, so $f_{r, u} = 0$ for all $r > u$, and otherwise 
\[
f_{r, u} = \hspace{-0.5em} \sum_{r \le s \le t \le u} Z^{-1}_{r, s} L^{(A)}_{s, t} Z_{t, u}
\quad\text{with}\quad
Z^{-1}_{r, s} = \left(\gamma_{m+1}\right)_{r, s} + \sum_{k = 1}^{s - r} (-1)^{k} 
\hspace{-2em}
\sum_{r = s_{0} < s_{1} < \cdots < s_{k} = s} 
\hspace{-2em}
Z_{s_{0}, s_{1}} Z_{s_{1}, s_{2}} \cdots Z_{s_{k-1}, s_{k}},
\]
where the formula for $Z^{-1}_{r, s}$ follows from the fact that $1 - Z$ is nilpotent.  
In particular, if $r < u$ then isolating all instances of $Z_{r, u}$, $Z_{r+1, u}$, and $Z_{r, u-1}$ in the above formula shows that $f_{r, u}$ has the form
\begin{align}
\label{eq:fru_properties}
f_{r, u} 
&= 
L^{(A)}_{r, r}Z_{r, u}
-
Z_{r, u}L^{(A)}_{u, u}
+
L^{(A)}_{r, r+1} Z_{r+1, u}
- 
Z_{r, r+1} L^{(A)}_{r+1, r+1} Z_{r+1, u} 
+
Z_{r, r+1} Z_{r+1, u} L^{(A)}_{u, u}
\nonumber
\\
&\quad - Z_{r, u-1} L^{(A)}_{u-1, u} 
+ 
Z_{r, u-1} Z_{u-1, u} L^{(A)}_{u, u}
-
Z_{r, u-1} L^{(A)}_{u-1, u-1}Z_{u-1, u}
+
\text{lower terms}, 
\nonumber\\[1ex]
&= 
\big(L^{(A)}_{r, r}-L^{(A)}_{u, u}\big) Z_{r, u}
+
\big( L^{(A)}_{r, r+1} + (L^{(A)}_{u, u} - L^{(A)}_{r+1, r+1}) Z_{r, r+1} \big)Z_{r+1, u}
\nonumber
\\
&\qquad\qquad 
\big( 
- L^{(A)}_{u-1, u} 
+
(
L^{(A)}_{u, u}
-
L^{(A)}_{u-1, u-1}
) Z_{u-1, u} 
\big)Z_{r, u-1} 
+ \text{lower terms}, 
\end{align}
where `lower terms' means products of $Z_{i, j}$ with $j - i < u - r - 1$.  
As  $L^{(A)}_{k, k+1} = 0$ and $L^{(A)}_{k, k} = L^{(A)}_{k+1, k+1} = \gamma_{m+1}$, this immediately gives that $f_{k, k+1} = 0$.  

Returning to our ideal $I_{k}$, the vanishing of $f_{k, k+1}$ and $f_{r, u}$ for $r > u$ implies that 
\[
I_{k} = \langle f_{r, u} \;|\; (r, u) \in \mathcal{I} \rangle
\qquad\text{for}\qquad
\mathcal{I} = \left \{ (i, j) \;\middle|\; 
\!\!
\begin{array}{l}
\text{$i < j$ and $w_{k}^{-1}(i) > w_{k}^{-1}(j) + 1$}\\
\text{and also $(i, j) \neq (k, k+1)$} 
\end{array}
\!\!
\right \}.
\]
Now define a map
\[
\begin{array}{rrcl}
\phi: \!&\! \mathcal{I} \!&\! \to \!&\! \{(i, j) \;|\; \text{$i<j$ and $w^{-1}_{k}(i) > w_{k}^{-1}(j)$}\} \\[1ex]
&\! (r, u) \!&\!\mapsto \!&\!
\begin{cases}
(r, u) & \text{if $L^{(A)}_{r, r} \neq L^{(A)}_{u, u}$,} \\
(r+1, u) & \text{if $L^{(A)}_{r, r} = L^{(A)}_{u, u}$ and $r \neq k$,} \\
(r, u-1) & \text{if $L^{(A)}_{r, r} = L^{(A)}_{u, u}$ and $r = k$.} 
\end{cases}
\end{array}
\]
One can verify directly that this map is well defined and injective; our set $\mathcal{J}$ is the image $\phi(\mathcal{I})$.  

By analyzing~\eqref{eq:fru_properties} in cases, we show that if $(r, u) \in \mathcal{I}$ and $(i, j) = \phi(r, u)$, the leading monomial of $f_{r, u}$ is $z_{i, j}$.  
By a refinement of Buchberger's criterion (see e.g.~\cite[Prop.~4 of Ch.~2]{CLOS}), this proves $\mathrm{in}_{\succ}(I_{k}) = \langle z_{i, j} \;|\; (i, j) \in \mathcal{J} \rangle$ and therefore completes the proof.

\textbf{Case $L^{(A)}_{r, r} \neq L^{(A)}_{u, u}$:} 
The leading monomial of $f_{r, u}$ is $z_{r, u}$; indeed this follows immediately from~\eqref{eq:fru_properties} as the coefficient  $L^{(A)}_{r, r} - L^{(A)}_{u, u}$ of $Z_{r, u}$ is nonzero and $Z_{r, u} = z_{r, u}$.  

\textbf{Case $L^{(A)}_{r, r} = L^{(A)}_{u, u}$ and $r \neq k$:}  
We show the leading monomial is $Z_{r+1, u} = z_{r+1, u}$.  
Observe that $r \neq k$ for $(r, u) \in \mathcal{I}$ implies that either $r, u \le k+1$ or $r, u > k+1$.
Combining this with the block decomposition of $L^{(A)}$, we can have $L^{(A)}_{r, r} = L^{(A)}_{u, u}$ only if $L^{(A)}_{r, r} = L^{(A)}_{r+1, r+1} = \cdots = L^{(A)}_{u, u}$ and also $L^{(A)}_{r, r+1} = L^{(A)}_{r+1, r+2} = \cdots = L^{(A)}_{u-2, u-1} = 1$ and $L^{(A)}_{u-1, u} = \delta_{u, k+1}$.
Therefore~\eqref{eq:fru_properties} simplifies to
\[
f_{r, u} = 
z_{r+1, u} 
-
\delta_{u, k+1} Z_{r, u-1}
+
\text{lower terms}.
\]

\textbf{Case $L^{(A)}_{r, r} = L^{(A)}_{u, u}$ and $r = k$:}  
We show the leading monomial is $Z_{r, u-1}  = z_{r, u-1}$.  
Here the block decomposition of $L^{(A)}$ implies that $L^{(A)}_{r, r} = L^{(A)}_{u, u}$ only if $L^{(A)}_{r, r} = L^{(A)}_{r+1, r+1} = \cdots = L^{(A)}_{u, u}$ and $L^{(A)}_{r, r+1} = L^{(A)}_{r+1, r+2} = 0$ and $L^{(A)}_{r+2, r+3} = \cdots = L^{(A)}_{u-1, u} = 1$.
Hence~\eqref{eq:fru_properties} simplifies to
\[
f_{r, u} = 
- z_{r, u-1}
+
\text{lower terms}.\qedhere
\] 
\end{proof}

\begin{eg}
\label{eg:reduced_computation}
Let $n = 9$, $m = 1$,  $(b_{1}, b_{2}) = (4, 4)$, and $A = (3, 2)$, so that $k = 5$.  
Then writing $\gamma = \gamma_{1}$ and $\delta = \gamma_{2}$, we have
\[
L^{(A)} = 
\left(\!\!
\begin{array}{ccccc|c|ccc}
\gamma & 1 & 0 & 0 & 0 & 0 & 0 & 0 & 0 \\
0 & \gamma & 1 & 0 & 0 & 0 & 0 & 0 & 0 \\
0 & 0 & \gamma & 0 & 0 & 0 & 0 & 0 & 1 \\
0 & 0 & 0 & \delta & 1 & 0 & 0 & 0 & 0 \\
0 & 0 & 0 & 0 & \delta & 0 & 1 & 0 & 0 \\ \hline
0 & 0 & 0 & 0 & 0 & \delta & 0 & 0 & 0 \\ \hline
0 & 0 & 0 & 0 & 0 & 0 & \delta & 1 & 0 \\
0 & 0 & 0 & 0 & 0 & 0 & 0 & \delta & 0 \\
0 & 0 & 0 & 0 & 0 & 0 & 0 & 0 & \gamma \\
\end{array}\!\!
\right),
\quad
Z = 
\left(\!\!
\begin{array}{ccccc|c|ccc}
1 & z_{12} & z_{13} & z_{14} & 0 & z_{16} & 0 & 0 & 0 \\
0 & 1 & z_{23} & z_{24} & 0 & z_{26} & 0 & 0 & 0 \\
0 & 0 & 1 & z_{34} & 0 & z_{36} & 0 & 0 & 0 \\
0 & 0 & 0 & 1 & 0 & z_{46} & 0 & 0 & 0 \\
0 & 0 & 0 & 0 & 1 & z_{56} & z_{57} & z_{58} & z_{59} \\ \hline
0 & 0 & 0 & 0 & 0 & 1 & 0 & 0 & 0 \\ \hline
0 & 0 & 0 & 0 & 0 & 0 & 1 & z_{78} & z_{79} \\
0 & 0 & 0 & 0 & 0 & 0 & 0 & 1 & z_{89} \\
0 & 0 & 0 & 0 & 0 & 0 & 0 & 0 & 1\\
\end{array}\!\!
\right),
\]
and 
\[
Z^{-1} L^{(A)} Z =
\left(\!\!
\begin{array}{ccccc|c|ccc}
\gamma & 1 & \bf f_{13} &  \bf f_{14} & f_{15} &  \bf f_{16} & f_{17} & f_{18} & f_{19} \\
0 & \gamma &  1 &  \bf f_{24} & f_{25} &  \bf f_{26} & f_{27} & f_{28} & f_{29} \\
0 & 0 & \gamma &   f_{34} & f_{35} &  \bf f_{36} & f_{37} & f_{38} & f_{39}  \\
0 & 0 & 0 & \delta & 1 & f_{46} & f_{47} &  f_{48} & f_{49}  \\
0 & 0 & 0 & 0 & \delta & \bf 0 & 1 & \bf f_{58} & \bf f_{59}  \\ \hline
\bf 0 &\bf  0 &\bf  0 &\bf  0 &  0 & \delta & 0 & f_{68} & f_{69} \\ \hline
\bf 0 &\bf  0 &\bf  0 &\bf  0 &\bf  0 & 0 & \delta & 1 & \bf f_{79} \\
\bf 0 &\bf  0 &\bf  0 &\bf  0 &\bf  0 & 0 & 0 & \delta & f_{89} \\
 0 &\bf  0 &\bf  0 &\bf  0 &\bf  0 & 0 & 0 & 0 & \gamma \\
\end{array}\!\!
\right),
\]
where we write $f_{r, u}$ for the non-constant entries of $Z^{-1} L^{(A)} Z$.  
We have bolded the entries of $Z^{-1} L^{(A)} Z$, including zero entries, that appear in the defining equations of $\rho\big(\hessSch(L; \Delta) \cap X_\circ^{w_k}(E^{(A)}_\bullet)\big)$.  
The nonzero $f_{i, j}$ polynomials that define the ideal $I_{k}$ are, ordered by decreasing leading term,
\begin{align*}
f_{16} &= (\gamma - \delta) z_{16} + (-\gamma + \delta) z_{26} z_{12} + z_{26} + (-\gamma + \delta) z_{36} z_{13} + (\gamma - \delta) z_{36} z_{23} z_{12} - z_{36} z_{12} \\
& \qquad \qquad \qquad \qquad \qquad \qquad \qquad - z_{14} z_{56} + z_{24} z_{56} z_{12} + z_{13} z_{56} z_{34} - z_{56} z_{34} z_{23} z_{12},
\\[1ex]
f_{59} &= (-\gamma + \delta) z_{59} + (\gamma - \delta) z_{58} z_{89} + (\gamma - \delta) z_{79} z_{57} + z_{79} + (-\gamma + \delta) z_{57} z_{89} z_{78} - z_{57} z_{89},
\\[1ex]
f_{26} &= (\gamma - \delta) z_{26} + (-\gamma + \delta) z_{36} z_{23} + z_{36} - z_{24} z_{56} + z_{56} z_{34} z_{23},
\\[1ex]
f_{58} &= -z_{57} + z_{78},
\\[1ex]
f_{36} &= (\gamma - \delta) z_{36} - z_{56} z_{34},
\\[1ex]
f_{14} &= (\gamma - \delta) z_{14} + (-\gamma + \delta) z_{24} z_{12} + z_{24} + (-\gamma + \delta) z_{13} z_{34} + (\gamma - \delta) z_{34} z_{23} z_{12} - z_{34} z_{12},
\\[1ex]
f_{79} &= (-\gamma + \delta)z_{79} + (\gamma - \delta)z_{89} z_{78} + z_{89},
\\[1ex]
f_{24} &= (\gamma - \delta)z_{24} + (-\gamma + \delta)z_{34}z_{23} + z_{34},\quad\text{and}
\\[1ex]
f_{13} &= z_{23} - z_{12}.
\end{align*}
We thus see that the initial ideal of $I_{k}$ is generated by $\{z_{16}, z_{59}, z_{26}, z_{57}, z_{36}, z_{14}, z_{79}, z_{24}, z_{23}\}$.
\end{eg}

\section{Pairing components with forest polynomials}
\label{section:forest_result}

This section concerns forest polynomials, recalling essential facts in~\ref{sec:forest_recall}, stating our main result and its corollaries in~\ref{sec:forest_theorem}, and proving the main result in~\ref{sec:forest_proof}.  

\subsection{Recollection of Forest Polynomials}
\label{sec:forest_recall}
\newcommand{\trivtree}{\bullet}

This subsection consists of entirely expository material summarizing some relevant details of the work of Nadeau, Tewari, and Spink on forest polynomials~\cite{nadeau2026quasisymmetricdivideddifferences, nadeau2024geometryquasisymmetriccoinvariants}.  

In the remainder of this paper we use the term tree to mean a rooted plane binary tree $T$, so that every non-leaf vertex $v$ has a unique left child $v_{L}$ and right child $v_{R}$.   
The size of a tree $|T|$ is the number of internal vertices.  
Let $\trivtree$ and $\wedge$ be the unique binary trees with sizes $0$ and $1$, respectively.

\begin{figure}
\begin{center}
\includegraphics[page=1]{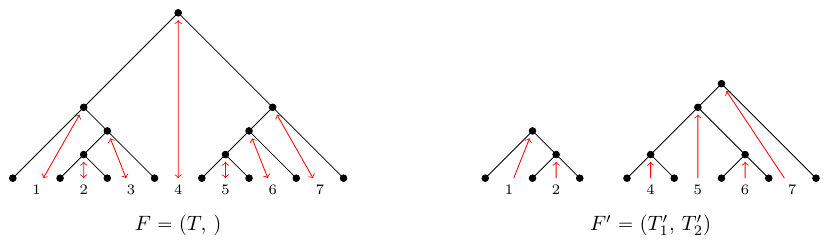}
\end{center}
\caption{Two indexed forests $F$ and $F'$ with the canonical labeling for each indicated by red arrows.  
The forest $F$ consists of a single tree $T$, while $F'$ comprises two trees $T_{1}'$ and $T_{2}'$.}
\label{fig:forestexamples}
\end{figure}

An \emph{indexed forest} is an ordered collection $F = (T_{1}, T_{2}, \ldots, T_{\ell})$ of binary trees such that $T_{\ell} \neq \trivtree$.  
(Equivalently one may think of $F$ as an infinite sequence of trees where all but finitely many are $\trivtree$, with $T_{\ell}$ the last nontrivial tree.)
Let 
\[
\IN(F) = \{\text{internal vertices of $F$}\}.
\]
Define the \emph{canonical labeling}
\[
\rho: \IN(F) \to \{1, \ldots, |F| + \ell\} \setminus \{|T_{1}| + 1, |T_{1}| + |T_{2}| + 2, \ldots, |T_{1}|+\cdots+|T_{\ell}| + \ell\}
\]
to be the bijection for which $\rho^{-1}(i)$ is the first common ancestor of the $i$th and $(i+1)$st leaf (from left to right).  
We will abuse notation and identify each internal vertex with its canonical label. 
See, for example, Figure~\ref{fig:forestexamples}.

A \emph{semistandard labeling} of an indexed forest $F$ is a function $\kappa: \IN(F) \to  \ZZ_{>0}$ such that for all $v \in \IN(F)$, 
\begin{enumerate}
\item $\kappa(v_{L}) \ge \kappa(v)$ when $v_{L} \in \IN(F)$, 
\item $\kappa(v) < \kappa(v_{R})$ when $v_{R} \in \IN(F)$, and

\item $\kappa(v) \le \rho(v)$.

\end{enumerate}
For an indexed forest $F$, the corresponding \emph{forest polynomial}~\cite[Definition 3.4]{NT} is 
\[
\mathfrak{P}_{F}
=
\sum_{\substack{\text{semistandard} \\ \kappa: \IN(F) \to [n]}}
\left( \prod_{v \in \IN(F)} x_{\kappa(v)} \right).
\]

For example, if $F$ is taken as in Figure~\ref{fig:forestexamples}, any semistandard labeling must label the root $r$ and its left child $r_{L}$ with $1$ and label the remaining descendants of $r_{L}$ with $2$.  
Summing over the possible labels of $r_{R}$ and its descendants gives:
\begin{multline*}
\mathfrak{P}_{F} = x_{1}^{2}x_{2}^{2}\Big(
x_{5}^{3} + x_{4}^{3} + x_{3}^{3} + x_{2}^{3}
+ x_{5}x_{4}x_{3} + x_{5}x_{4}x_{2} + x_{5}x_{3}x_{2} + x_{4}x_{3}x_{2} + x_{5}^{2}x_{4} + x_{5}x_{4}^{2}  \\
+ x_{5}^{2}x_{3} + x_{5}x_{3}^{2} 
+ x_{5}^{2}x_{2} + x_{5}x_{2}^{2} 
+ x_{3}^{2}x_{3} + x_{4}x_{3}^{2} 
+ x_{4}^{2}x_{2} + x_{4}x_{2}^{2} 
+ x_{3}^{2}x_{2} + x_{3}x_{2}^{2} \Big).
\end{multline*}

The \emph{left support} of a forest $F$ is the set
\[
\lsupp(F) = \{ \rho(v) \;|\; \text{$v \in \IN(F)$ has $v_{L}$ a leaf}\}.
\]
Then the forest polynomial $\mathfrak{P}_{F}$ depends only on $x_{1}, \ldots, x_{\max(\lsupp(F))}$. 
Let 
\[
\for = \{\text{indexed forests $F$ with $\lsupp(F) \subseteq [n]$}\},
\]
which is the set for which $\mathfrak{P}_{F} \in \mathbb{Z}[x_{1}, \ldots, x_{n}]$.  
Our results will concern the smaller subset
\[
\tree = \{F \in \for \;|\; \text{$|F| = n-1$ and $F$ is a tree}\}.
\]

\begin{thm}[{\cite[Prop.~6.7 and Theorem~9.7 (1)]{nadeau2026quasisymmetricdivideddifferences}}]
The set $\{\mathfrak{P}_{F} \;|\; F \in \for\}$ is a basis for $\ZZ[x_{1}, \ldots, x_{n}]$.  
Moreover, the set $\{\mathfrak{P}_{F} \;|\; F \in \tree\}$ remains linearly independent in the coinvariant algebra $\ZZ[x_{1}, \ldots, x_{n}]/ I^{+}_{n}$.  
\end{thm}

Forest polynomials were developed by Nadeau and Tewari in~\cite{NT} to simplify computing Postnikov's divided symmetrization (DS) operation.  
We need a generalization of the DS operation: for $i, j \in \{1, \ldots, n\}$ with $i < j$, let
\[
\DS[i, j](\varphi)
=
\sum_{w \in S_{[i, j]}} w \frac{\varphi}{(x_{i} - x_{i+1}) \cdots (x_{j-1} - x_{j})}
\qquad\text{for $\varphi \in \ZZ[x_{1}, x_{2}, \ldots]$},
\]
where $S_{[i, j]} \subseteq S_{(\infty)}$ is the subset of permutations which fix all numbers outside of $[i, j]$.

We next describe the effect of DS on forest polynomials.  
For $S \subseteq \IN(F)$, say that $F$ is \emph{$S$-trimmable} if $S$ is closed under the operation of taking non-leaf children in $F$.  
Note that if $S$ contains a consecutive interval $[i, j]$ and $F$ is $S$-trimmable, then the vertices of $[i, j]$ must form a subtree of $F$.   

\begin{figure}[hbt]
\begin{center}
\includegraphics[page=2]{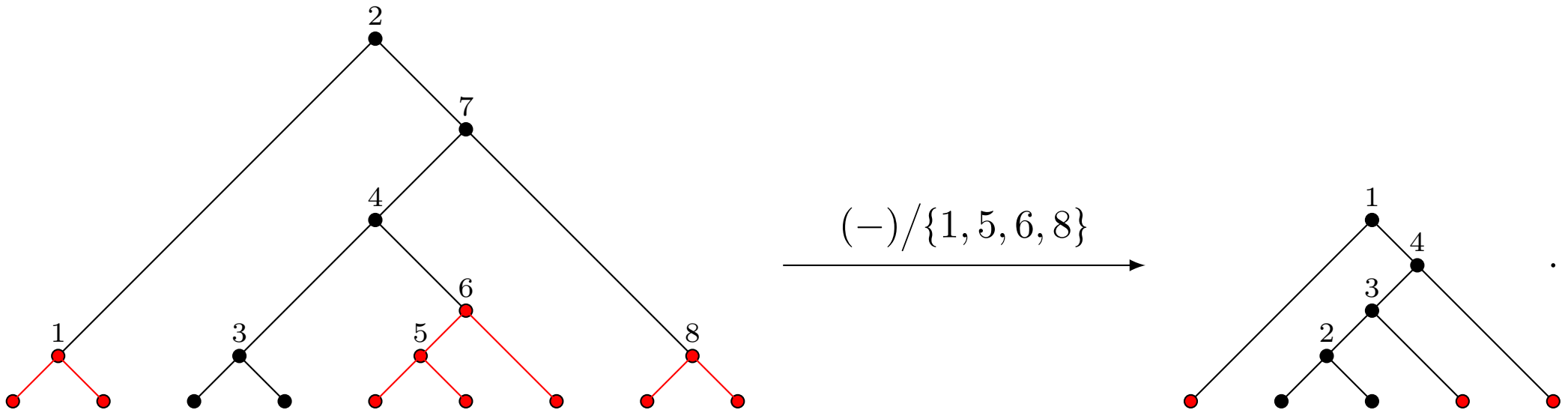}
\end{center}
\caption{An indexed forest $F$ and the quotient $F/\{1, 5, 6, 8\}$.  The forest $F$ is $S$-trimmable if and only if $S$ is a union of the sets $\{1\}$, $\{3\}$, $\{5\}$, $\{8\}$, $\{5, 6\}$, $\{3, 4, 5, 6\}$, $\{3, \ldots, 8\}$, and $[8]$.}
\label{fig:SQuot}
\end{figure}

Now assume that $F$ is $S$-trimmable for some $S \subseteq \IN(F)$.  
Define the \emph{restriction $F|_{S}$} to be the induced subgraph of $F$ on $S \cup \{\text{leaves}\}$, which is an indexed forest.    
Further define the \emph{trimming} $F/S$ as the indexed forest obtained from $F$ by contracting each tree in $F|_{S}$ to a single leaf.  
Trimming by $S$ changes the canonical label of an internal vertex by $i \mapsto i - \#(S \cap [i-1])$.  See, for example, Figure~\ref{fig:SQuot}.

A \emph{linear extension} of a forest $F$ is an ascending chain of sets $S_{1} \subseteq \cdots \subseteq S_{|F|}$ such that $|S_{i}| = i$ and $F$ is $S_{i}$-trimmable.  Let
\[
\mathscr{L}(F) = \{\text{linear extensions of $F$}\}.
\]
For example, 
\[
\{3\} \subseteq \{3, 5\} \subseteq \{3, 5, 6\} \subseteq \{2, 5, 6, 8\} \subseteq \{1, 3, 5, 6, 8\} \subseteq \{1, 3, 4, 5, 6, 8\} \subseteq \big([8] \setminus \{2\}\big) \subseteq [8]
\]
is a linear extension of the forest in Figure~\ref{fig:SQuot}, which we compute to have $105$ total linear extensions.  

The following result is an adaptation of a theorem by Nadeau, Spink, and Tewari~\cite{nadeau2024geometryquasisymmetriccoinvariants}.  The statement is morally equivalent to~\cite[Theorem 9.1]{nadeau2024geometryquasisymmetriccoinvariants} and implicit in the proof but not stated explicitly, so we include a brief proof to connect the dots for the uninitiated.

\begin{prop}[{cf.~\cite[Theorem 9.1]{nadeau2024geometryquasisymmetriccoinvariants}}]
\label{prop:DS_computer}
Let $F \in \for$, and, for $1\le i < j \le n$, let $S = [i, j-1]$.  Then
\[
\DS[i, j](\mathfrak{P}_{F})\Big|_{\substack{x_{r+1} = 0 \\ \text{for $r \in S$}}}
= 
\begin{cases}
|\mathscr{L}(F|_{S})| \mathfrak{P}_{F/S}(x_{1}, \ldots, x_{i}, x_{j+1}, \ldots, x_{n}) & \text{if $F$ is $S$-trimmable,}\\[1ex]
0 & \text{otherwise.}
\end{cases}
\]
\end{prop}
\begin{proof}
We follow~\cite[\S9]{nadeau2024geometryquasisymmetriccoinvariants}.  
For $i \le r < s \le j$, define operators 
\begin{multline*}
\big(T_{r, s}(f)\big) (x_{1}, x_{2}, x_{3}, \ldots) \\[1ex]
= \frac{f(x_{1}, \ldots, x_{r}, x_{s}, x_{r+1}, \ldots, x_{s-1}, x_{s+1}, \ldots) - f(x_{1}, \ldots, x_{r-1}, x_{s}, x_{r}, \ldots, x_{s-1}, x_{s+1}, \ldots)}{x_{r} - x_{s}}
\end{multline*}
on the space of all polynomials.  
These operators have the property that $T_{r, s}(f) |_{x_{r}, x_{s} = 0} = T_{r, s+1}(f) |_{x_{r}, x_{s} = 0}$. Now~\cite[Theorem 9.1]{nadeau2024geometryquasisymmetriccoinvariants} states that $\DS[i, j] = T_{i, i+1} \big( T_{i, i+2} + T_{i+1, i+2} \big) \cdots  \big( T_{i, j} + \cdots + T_{j-1, j} \big)$, so specializing $x_{i+1} = \cdots = x_{j} = 0$ gives
\[
\DS[i, j](\mathfrak{P}_{F})\big|_{x_{i+1} = \cdots = x_{j} = 0} = T_{i, j} \big( T_{i, j} + T_{i+1, j} \big) \cdots  \big( T_{i, j} + \cdots + T_{j-1, j} \big)(\mathfrak{P}_{F})|_{x_{i+1} = \cdots = x_{j} = 0}.
\]

Finally, an earlier result~\cite[Theorem 6.1]{nadeau2026quasisymmetricdivideddifferences} of Nadeau--Spink--Tewari shows that forest polynomials satisfy
\[
T_{r, s}(\mathfrak{P}_{F})|_{x_{s} = 0} = \begin{cases}
\mathfrak{P}_{F / \{r\}}(x_{1}, \ldots, x_{s-1}, x_{s+1}, \ldots) & \text{if $F$ is $\{r\}$-trimmable,} \\
0 & \text{otherwise}.
\end{cases}
\]
Thus, a term $T_{i_{1}, j} T_{i_{2}, j} \cdots T_{i_{\ell}, j}(\mathfrak{P}_{F})|_{x_{i+1} = \cdots = x_{j} = 0}$ is nonzero if and only if $F$ is $\{i_{\ell}\}$-trimmable, $F/\{i_{\ell}\}$ is $\{i_{\ell-1}\}$-trimmable, and so on.  But then $F/\{i_{\ell}\}/\{i_{\ell-1}\} / \cdots / \{i_{1}\} = F/S$, and the sequence $(i_{\ell}, i_{\ell-1}, \ldots, i_{1})$ is equivalent to the data of a linear extension of $F|_{S}$ under the re-indexing of canonical labels.
\end{proof}

\subsection{Pairing with components via forest polynomials}
\label{sec:forest_theorem}

We now state the main results of the section.  Define the set of \emph{$k$-split trees} to be
\[
\tree[k, n] = \{F \in \tree \;|\; \text{$F$ is $[k-1]$- and $[k+1, n-1]$-trimmable}\}.
\]
More concretely, this is the set of indexed forests consisting of a single tree with vertices $1, \ldots, n-1$ whose root has canonical label $k$.

\begin{eg}
For $n = 5$ and $k = 3$, there are two elements of $\tree[k, n]$:

\begin{center}
\includegraphics[page=3]{Figures/figures.pdf}
\end{center}
\end{eg}

Now recall from Theorem~\ref{thm:componentclass} that there is a unique class in $H^{\bullet}(\fl)$, which we denote $\mathfrak{C}_{k}$ from here on, that represents $C_{A}$ for every $A \in \mathcal{A}$ with $|A| = k$.  

\begin{thm}
\label{thm:componentforestproduct}
If $F \in \for$ has $|F| = n-1$, then
\[
\langle \mathfrak{C}_{k}, \mathfrak{P}_{F} \rangle_{\fl}
=
\begin{cases}
\#\mathscr{L}(F|_{[k-1]})\;\#\mathscr{L}(F|_{[n-1]\setminus [k]}) & \text{if $F \in \tree[k, n]$,} \\
0 & \text{otherwise.}
\end{cases}
\]
\end{thm}

The proof of the theorem is given in Section~\ref{sec:forest_proof}.  
Note that by degree consideration, the pairing of $\mathfrak{C}_{k}$ with any other forest polynomial is necessarily $0$.  

\begin{cor}
\label{cor:compnent_multiplicity}
We have 
\[
[\hess(L; \Delta)] = \sum_{k = 1}^{n-1} \binom{n-2}{k-1} \mathfrak{C}_{k}.
\]
\end{cor}
\begin{proof}
Theorem~\ref{thm:components_are_components} implies that
\[
[\hess(L; \Delta)] = \sum_{k = 1}^{n-1} m_{k} \mathfrak{C}_{k}
\qquad\text{for some $m_{1}, \ldots, m_{n-1} \in \ZZ$}.
\]
Moreover, as $[\hess(L; \Delta)]$ is equal to the class of the permutahedral variety, we can use~\cite[Proof of Theorem 5.11]{NT} to compute
\[
\langle [\hess(L; \Delta)], \mathfrak{P}_{F} \rangle_{\fl} = 
\begin{cases}
|\mathscr{L}(F)| & \text{if $F$ is $[n-1]$-trimmable and $F/[n-1] = \circ$} \\
0 & \text{otherwise.}
\end{cases}
\]
Now let $F$ be a $k$-split tree.  
Then clearly $F$ is $[n-1]$-trimmable and has $F/[n-1] = \circ$, so by Theorem~\ref{thm:componentforestproduct}, 
\[
|\mathscr{L}(F)| = m_{k} \; |\mathscr{L}(F|_{[k-1]})| \; |\mathscr{L}(F|_{\{k+1, \ldots, n\}})|.
\]
Finally, there is a surjective, $\binom{n-2}{k-1}$-to-one map from $\mathscr{L}(F)$ to $\mathscr{L}(F|_{[k-1]}) \times \mathscr{L}(F|_{\{k+1, \ldots, n-1\}})$, namely the one that takes a linear extension
\[
S_{1} \subseteq \cdots \subseteq S_{n-1}
\]
of $F$ and sends it to the pair of linear extensions obtained by intersecting each $S_{i}$ with $[k-1]$ and $\{k+1, \ldots, n-1\}$ and then removing any repeated sets.  Thus $m_{k}=\binom{n-2}{k-1}$.
\end{proof}

The coefficient $m_k$ in Corollary~\ref{cor:compnent_multiplicity} counts the components $C_{A}$ with $|A|=k$ according to their scheme-theoretic multiplicity.  
We give a partial result and a conjecture on these scheme-theoretic multiplicities based on what we know about the number of components.


\begin{cor}
\label{cor:geometric_multiplicity}
For $A \in \mathcal{A}$, let $m_{A}$ denote the multiplicity of $\hess(L; \Delta)$ along $C_{A}$.  Then:
\begin{enumerate}
\item if $L$ is semisimple, then $m_{A} = 1$ for all $A$, and

\item if $L$ is nilpotent, then $m_{(k)} = \binom{n-2}{k-1}$.

\end{enumerate}
\end{cor}
\begin{proof}
By the definition of the class of a scheme (see \cite[\S 1.6]{fulton2013intersection}) and Theorem~\ref{thm:components_are_components}, we have
\[
[\hess(L; \Delta)] = \sum_{A \in \mathcal{A}} m_{A} [C_{A}].
\]
Moreover, the classes $\mathfrak{C}_k$ are linearly independent: the sets $\tree[k,n]$ are disjoint and nonempty, so for each $k$ there exists a forest $F \in \tree[n]$ such that $\langle \mathfrak{C}_j, \mathcal{P}_F\rangle_{\fl} \neq 0$ if $j=k$ and $\langle \mathfrak{C}_j, \mathcal{P}_F\rangle_{\fl}=0$ otherwise. 
Therefore $\sum_{A \in \mathcal{A} \;:\; |A| = k} m_{A} = \binom{n-2}{k-1}$. 
Proceeding in cases, if $L$ is semisimple there are $\binom{n-2}{k-1}$-many summands, so each $m_{A} = 1$, and if $L$ is nilpotent there is one summand $A=(k)$, and $m_{(k)} = \binom{n-2}{k-1}$. 
\end{proof}

We conclude with a general conjecture in the spirit of Corollary~\ref{cor:geometric_multiplicity}.  
While the formula below is geometrically natural and holds empirically, we do not have a proof.

\begin{conj}
\label{conj:multiplicity}
If  $A = (a_{1}, \ldots, a_{m+1})$ then $\displaystyle m_{A} = \binom{b_{1}}{a_{1}} \times \cdots \times \binom{b_{m}}{a_{m}} \times \binom{b_{m+1}-1}{a_{m+1}-1}$.
\end{conj}

\subsection{Proof of Theorem~\ref{thm:componentforestproduct}}
\label{sec:forest_proof}

We now begin the proof of Theorem~\ref{thm:componentforestproduct}, which makes use of several intermediate results.  

\begin{lem}
\label{lem:monksforproof}
For $k \in \{1, \ldots, n-1\}$,
\[
(x_{1} + \cdots + x_{k}) \mathfrak{S}_{w_{k}} 
\equiv
\frac{1}{\binom{n}{k}} \prod_{\substack{i\le k \\ k < j}} (x_{i} - x_{j}).
\]
\end{lem}
\begin{proof}
Let $J = \{(i, j) \;|\; i \le k < j\}$.  Furthermore, let $w_0^k\in S_n$ be given by $w_0^k=[k,\ldots,1,n,\ldots,k]$; this is the longest element in the the stabilizer subgroup $S_{k, n-k} \subseteq S_{n}$ of the set $[k]$.  For any diagonal regular semisimple element $s$, the regular semisimple Hessenberg scheme is reduced, and 
\[
\hessSch(s; J) = 
\bigsqcup_{w \in S_{n}/S_{k, n-k}} w X^{w_0^k},
\]
where $w_0^k$ is the longest element in $S_{k, n-k}$. 
(Note the essential set $\mathrm{Ess}(w_0^k)=\{(k,k)\}$, and $r_{w_0^k}(k,k)=k$, so $$X^{w_0^k}=\{F_\bullet\mid F_k=\langle \vec{e}_1,\ldots,\vec{e}_k\rangle\}\cong\fl[k]\times\fl[n-k],$$
since a choice of a flag in $X^{w_0^k}$ amounts to choosing a flag in $E_k=\langle \vec{e}_1,\ldots,\vec{e}_k\rangle$ and a flag in $\mathbb{C}^n/E_k$.)

As $|S_{n}/S_{k, n-k}| = \binom{n}{k}$, by Theorem~\ref{thm:hessclass}, we have 
\[
\frac{1}{\binom{n}{k}} \prod_{(i, j) \in J} (x_{i} - x_{j}) = [X^{w_0^k}].
\]
On the other hand, Monk's rule states that 
$$[X^{w_0s_k}][X^{w_k}]=[X^{w_0^k}],$$
so the result follows.
\end{proof}

\begin{prop}
\label{prop:component_degree}
For $\varphi \in \ZZ[x_{1}, \ldots, x_{n}]$ with $\deg(\varphi) = n-1$, we have
\[
\langle \mathfrak{C}_{k},  \varphi \rangle_{\fl}
=
\DS[k+1,  n] \circ \DS[1, k] \left( \varphi \right) 
\Big|_{\substack{x_{1} = 1 \\ x_{k+1} = -1 \\ x_{i} = 0 \; i \notin \{1, k+1\}}}.
\]
\end{prop}
\begin{proof}
In this proof, we write 
\[
\Delta_{n, m} = \prod_{n \le i < j \le m} (x_{i} - x_{j})
\qquad\text{and}\qquad
\Delta_{n, m}^{+} = \prod_{\substack{n \le i < j \le m \\ j \neq i+1}} (x_{i} - x_{j}).
\]
Then by Theorem~\ref{thm:componentclass}, we have
\[
\langle \mathfrak{C}_{k},  \varphi \rangle_{\fl}
=
\sum_{w \in S_{n}} w\left( \frac{ \varphi \mathfrak{S}_{\omega_{0} w_{k}} \Delta_{1, k}^{+} \Delta_{k+1, n}^{+}  }{ \prod_{i<j} x_{i} - x_{j}}\right)
=
\sum_{w \in S_{n}/S_{k, n-k}}w 
\sum_{u \in S_{k, n-k}} u \left(\frac{ \varphi \mathfrak{S}_{\omega_{0} w_{k}}\Delta_{1, k}^{+} \Delta_{k+1, n}^{+}  }{\Delta_{1, n}}\right),
\]
where $S_{k, n-k} \subseteq S_{n}$ is the stabilizer of $[k]$.  
Now 
\[
\frac{\mathfrak{S}_{\omega_{0} w_{k}}}{\prod_{\substack{i\le k \\ k < j}} (x_{i} - x_{j})}
\]
is invariant under that action of $S_{k, n-k}$, so the above sum is 
\[
\sum_{w \in S_{n}/S_{k, n-k}} \hspace{-0.5em} w 
\left( \frac{\mathfrak{S}_{\omega_{0} w_{k}}}{\prod_{\substack{i\le k \\ k < j}} (x_{i} - x_{j})}
\sum_{u \in S_{k, n-k}} u \left( \frac{ \varphi \Delta_{1, k}^{+} \Delta_{k+1, n}^{+}  }{\Delta_{1, k} \Delta_{k+1, n}} \right)\right).
\]
We then evaluate the inner sum:
\begin{align*}
\sum_{u \in S_{k, n-k}} \hspace{-0.5em} u \left(\frac{ \varphi \Delta_{1, k}^{+} \Delta_{k+1, n}^{+}  }{\Delta_{1, k} \Delta_{k+1, n}} \right)
&= \sum_{u \in S_{k, n-k}} \hspace{-0.5em} u \left( \frac{ \varphi }{(x_{n-1} - x_{n}) \cdots (x_{k+1} - x_{k+2}) (x_{k-1} - x_{k}) \cdots (x_{1} - x_{2})}\right) \\
&\hspace{-8em}= \sum_{u_{1} \in S_{[k+1, n]}} \hspace{-0.5em}u_{1} \left( \frac{1}{(x_{n-1} - x_{n}) \cdots (x_{k+1} - x_{k+2})} 
\sum_{u_{2} \in S_{k}} u_{2} \left( \frac{ \varphi }{(x_{k-1} - x_{k}) \cdots (x_{1} - x_{2})} \right)\right)\\
&\hspace{-8em}= \DS[k+1,  n] \circ \DS[1, k] \left( \varphi \right).
\end{align*}
The result is a polynomial that is symmetric under the permutation of $x_{1}, \ldots, x_{k}$ and also of $x_{k+1}, \ldots, x_{n}$. 
It is also homogeneous of degree one, so we can write
\begin{equation}
\label{eq:degree_one_sym}
\DS[k+1,  n] \circ \DS[1, k] \left( \varphi \right) 
=
a(x_{1} + \cdots + x_{k}) + b(x_{k+1} + \cdots + x_{n}).
\end{equation}
Now we compute
\begin{multline*}
\sum_{w \in S_{n}/S_{k, n-k}} \hspace{-0.5em} w \left(
\frac{\mathfrak{S}_{\omega_{0} w_{k}}\big( a(x_{1} + \cdots x_{k}) + b(x_{k+1} + \cdots + x_{n}) \big)}{\prod_{\substack{i\le k \\ k < j}} x_{i} - x_{j}} \right) \\[5ex]
=
(a-b)\sum_{w \in S_{n}/S_{k, n-k}} \hspace{-0.5em} w \left(
\frac{\mathfrak{S}_{\omega_{0} w_{k}}(x_{1} + \cdots + x_{k}) }{\prod_{\substack{i\le k \\ k < j}} x_{i} - x_{j}}\right)
+
b (x_{1} + \cdots + x_{n}) \hspace{-0.5em} \sum_{w \in S_{n}/S_{k, n-k}} \hspace{-0.5em} w \left(
\frac{\mathfrak{S}_{\omega_{0} w_{k}}}{\prod_{\substack{i\le k \\ k < j}} x_{i} - x_{j}}\right).
\end{multline*}
By Lemma~\ref{lem:monksforproof}, the first sum evaluates to $(a-b)$, while degree considerations ensure that the second sum vanishes.  
Evaluating Equation~\eqref{eq:degree_one_sym} at $x_{1} = 1$, $x_{k} = -1$, and $x_{2} = \cdots = x_{k-1} = x_{k+1} = \cdots x_{n} = 0$ also gives $a-b$, completing the proof.
\end{proof}

\begin{proof}[Proof of Theorem~\ref{thm:componentforestproduct}]
By Proposition~\ref{prop:component_degree}, 
\begin{align*}
\langle \mathfrak{C}_{k},  \mathfrak{P}_{F} \rangle_{\fl}
&=
\DS[k+1,  n] \circ \DS[1, k] \left( \mathfrak{P}_{F} \right) \Big|_{\substack{x_{1} = 1 \\ x_{k+1} = -1 \\ x_{i} = 0 \; i \notin \{1, k+1\}}} \\
&=
\left( \DS[k+1,  n] \left( \DS[1, k] \left( \mathfrak{P}_{F} \right) \big|_{x_{2} = \cdots = x_{k} = 0} \right) \big|_{x_{k+2} = \cdots = x_{n} = 0}\right) \big|_{x_{1} = 1, x_{k+1} = -1}
\end{align*}
We can then compute the inner terms using Proposition~\ref{prop:DS_computer}, giving zero unless $F$ is $[k-1]$- and $[k+1, n-1]$-trimmable, in which case we get
\[
\#\mathscr{L}(F|_{[k-1]}) \; \#\mathscr{L}(F|_{[k+1,n-1]}) \; \mathfrak{P}_{F / ([n-1] \setminus \{k\})}(1, -1).
\]
As $|F| = n-1$ and $F \in \for$, the trimming $F / ([n-1] \setminus \{k\})$ must be either $\wedge$ or $\trivtree \wedge$.  Computing the forest polynomial for each, we see that 
\[
\mathfrak{P}_{\wedge} = x_{1}
\qquad\text{and}\qquad
\mathfrak{P}_{\trivtree \wedge} = x_{1} + x_{2},
\]
so $\langle \mathfrak{C}_{k},  \mathfrak{P}_{F} \rangle_{\fl} \neq 0$ only when $F / ([n-1] \setminus \{k\}) = \wedge$.  
This is equivalent to $F \in \tree[k, n]$.
\end{proof}

\section{Refining the Nadeau--Tewari formula}\label{sec:5}

Recall from Theorem~\ref{thm:componentclass} that, for an irreducible component $C_A\subseteq\hess(L; \Delta)$, the class $[C_A]\in H^*(\fl)$ depends only on $|A|$.  
In this section we extend Nadeau and Tewari's results from~\cite{NT} to give an analogous Schubert expansion for $\mathfrak{C}_k$.  
As before, let $\mathfrak{C}_k=[C_A]$ for any $A\in\mathcal{A}$ with $|A|=k$.
Theorem~\ref{thm:componentforestproduct} computes the pairing of each $\mathfrak{C}_k$ with forest polynomials.  

Nadeau and Tewari's formula begins with the \emph{$\Omega$-parking procedure}.  
This variation on the classic parking procedure produces, for each word $(v_{1}, \ldots, v_{m}) \in \mathbb{Z}^{m}_{\ge 1}$, an injective assignment $\Omega_{v} : [m] \to \ZZ$. 

The procedure is inductive.  Given $(v_{1}, \ldots, v_{m}) \in \ZZ_{\ge 1}^{m}$, fix $j \in [m]$, and assume that we have determined $\Omega_{v}(i)$ for all $i < j$.
\begin{enumerate}
\item If $v_{j} \notin \Omega_{v}([j-1])$, then set $\Omega_{v}(j) = v_{j}$;

\item otherwise, let $\{a, a+1, \ldots, b\}$ be the largest contiguous interval in $\Omega_{v}([j-1])$ that contains $v_{j}$.  
We assign $j$ to either $a-1$ or $b+1$ depending on the maximal $i \in [j-1]$ with $a \le \Omega_{v}(i) \le b$.  In particular:
\begin{itemize}
\item if $v_{j} \ge v_{i}$, set $\Omega_{v}(j) = b+1$, and

\item if $v_{j} < v_{i}$, set $\Omega_{v}(j) = a - 1$.

\end{itemize}
\end{enumerate}

For $w \in S_{n}$, let $\mathrm{Red}(w)$ denote the set of reduced words for $w$, and let
\[
\OmegaPark[w] =  \{ v \in \mathrm{Red}(w^{-1}) \;|\; \Omega_{v}([n-1]) \subseteq \ZZ_{\ge 1}\}.
\]

\begin{thm}
\label{thm:components_to_Schuberts}
For $k \in \{1, \ldots, n-1\}$, we have
\[
\mathfrak{C}_{k} = \sum_{\substack{w \in S_{n} \\ \ell(w) = n-1}} a_{w, k} [X^{w}]
\quad\text{where}\quad
a_{w, k} = \#\left\{v \in \OmegaPark[w]\;\middle|\; \begin{array}{c} 
\text{$v_{1}, \ldots, v_{k-1} \in [k-1]$,} \\
\text{and $\Omega_{v}(n-1) = k$} \end{array} \right\}.
\]
\end{thm}

\begin{rem}
We do not have a test for $w \in S_{n}$ to determine when $a_{w, k} \neq 0$, but a basic examination of the $\Omega$-parking procedure gives a necessary condition: either
\begin{itemize}
\item $w = s_{k}(u \times v)$ for $u \in S_{k}$ and $v \in S_{n-k}$ with $\ell(u) = k-1$ and $\ell(v) = n-k-1$, or

\item $w = u \times v$ for $u \in S_{k}$ and $v \in S_{n-k}$ with $\ell(u) \in \{k-1, k\}$ and $\ell(u) + \ell(v) = n-1$.

\end{itemize}
\end{rem}

\bigskip

In order to prove Theorem~\ref{thm:components_to_Schuberts}, we associate to each element of $\OmegaPark[w]$ a forest.  This is a specialization of a construction in~\cite{NT}, which develops an RSK-type insertion algorithm associating a pair of labeled forests to each reduced word.  

\begin{defn}[{\cite[\S 5.1]{NT}}]
The \emph{(left) insertion forest $F_{v}$} for $v \in \OmegaPark[w]$ is the unique indexed forest satisfying:
\begin{itemize}
\item $\IN(F_{v}) = \Omega_{v}([n-1])$, and 

\item for all $i < j \in [n-1]$, vertex $\Omega_{v}(i)$ is not an ancestor of vertex  $\Omega_{v}(j)$ in $F_{v}$.

\end{itemize}
\end{defn}

The forest $F_{v}$ can be constructed directly from $v \in \OmegaPark$ by a `forest insertion algorithm' that recursively builds a labeled indexed forest with $j$ nodes from the prefix  $(v_{1}, \ldots, v_{j})$.  
At step $j+1$, we add a new vertex $u_{new}$ with label $v_{j}$ to the existing forest.  
If the $v_{j}$th and $(v_{j}+1)$st leaves have different roots, make $u_{new}$ the parent of their respective roots.  Otherwise, make $u_{new}$ the parent of their shared root $r$ and the root of tree directly leftward or rightward, depending on whether the label of $r$ is strictly greater or weakly less than the label of $u_{new}$.   See Figure~\ref{fig:omega_parking} for an example of this construction.  

\begin{figure}[!hbt]
\begin{center}
\raisebox{-1.2cm}{\includegraphics[page=4, scale = 0.9]{Figures/figures.pdf}}
$\to$
\raisebox{-1.2cm}{\includegraphics[page=5, scale = 0.9]{Figures/figures.pdf}}
$\to$
\raisebox{-1.2cm}{\includegraphics[page=6, scale = 0.9]{Figures/figures.pdf}}
$\to$
\raisebox{-1.2cm}{\includegraphics[page=7, scale = 0.9]{Figures/figures.pdf}}
\\ $\to$
\raisebox{-1.2cm}{\includegraphics[page=8, scale = 0.9]{Figures/figures.pdf}}
$\to$
\raisebox{-1.2cm}{\includegraphics[page=9, scale = 0.9]{Figures/figures.pdf}}
$\to$
\raisebox{-1.2cm}{\includegraphics[page=10, scale = 0.9]{Figures/figures.pdf}}
\end{center}
\caption{Example of the $\Omega$-parking procedure.}
\label{fig:omega_parking}
\end{figure}

For $v \in \OmegaPark$, define the \emph{$P$-symbol} $P(v)$ to be the labeling $\Omega_{v}(j) \mapsto v_{j}$ of $F_{v}$; this is the labeled forest obtained at the end of our forest insertion algorithm.  
Let $\equiv_{\Omega}$ be the equivalence relation on $\OmegaPark$ given by $v \equiv_{\Omega} u$ if $P(v) = P(u)$; say that the \emph{shape} of an $\equiv_{\Omega}$-class $\mathcal{C}$ is the underlying indexed forest of $P(v)$ for any $v \in \mathcal{C}$.  

\begin{proof}[Proof of Theorem~\ref{thm:components_to_Schuberts}]
By~\cite[Theorem 1.4]{NT} we have
\[
\mathfrak{S}_{w} = \sum a_{w, F} \mathfrak{P}_{F},
\qquad\text{where}\qquad
a_{w, F} = \#\{\text{$\equiv_{\Omega}$-classes $\mathcal{C} \subseteq \mathrm{Red}(w^{-1})$ with shape $F$} \}.
\]
Hence, by Theorem~\ref{thm:componentforestproduct}, we need to show that
\begin{align*}
a_{w, k} 
= \langle \mathfrak{C}_k, \mathfrak{S}_{w} \rangle
= \sum a_{w, F} \langle \mathfrak{C}_k, \mathfrak{P}_{F} \rangle
= \sum_{F \in \tree[k, k]} a_{w, F} \big( \#\mathscr{L}(F|_{[k-1]})\;\#\mathscr{L}(F|_{[n-1]\setminus [k]}) \big),
\end{align*}
where $a_{w, k}$ is, as in the statement of the theorem, the number of $v \in \OmegaPark[w]$ such that $v_{1}, \ldots, v_{k-1} \in [k-1]$ and $\Omega_{v}(n-1) = k$.
We prove this equality by showing that
\[
\binom{n-2}{k-1} a_{w, k} 
=
\sum_{F \in \tree[k, k]} 
a_{w, F} \binom{n-2}{k-1} \big( \#\mathscr{L}(F|_{[k-1]})\;\#\mathscr{L}(F|_{[n-1]\setminus [k]}) \big).
\]
This we do by showing that both sides count the number of $v\in\OmegaPark[w]$ such that $F_v \in \for[k, n]$.  

To show the left hand side counts this quantity, note that, for $v\in\OmegaPark[w]$ with $F_v\in\tree[k, k]$, $\Omega_v(n-1)=k$.  Now let $a_1<\cdots<a_{k-1}$ be the elements of $\Omega_v^{-1}([k-1])$, let $b_1<\cdots<b_{n-k-2}$ be the elements of $\Omega_v^{-1}([n-1]\setminus [k])$, and let $\overline{v}$ be the reduced word $\overline{v}=(v_{a_1},\ldots,v_{a_{k-1}},v_{b_1},\ldots,v_{b_{n-k-2}}, v_k)$.  The map $v\mapsto\overline{v}$ is an $\binom{n-2}{k-1}$-to-1 map whose image is the set counted by $a_{w,k}$.

For the right hand side, first note that 
$$\#\mathscr{L}(F)=
\binom{n-2}{k-1} \big( \#\mathscr{L}(F|_{[k-1]})\;\#\mathscr{L}(F|_{[n-1]\setminus [k]}) \big),$$
since, given $F\in\for[k,n]$, we can construct a linear extension of $F$ from a linear extension of $F|_{[k-1]}$ and a linear extension of $F|_{[n-1]\setminus [k]}$ in $\binom{n-2}{k-1}$ ways by choosing which of the first $n-2$ steps are steps in the linear extension of $F|_{[k-1]}$ and taking each linear extension in order.  Now for each $\equiv_{\Omega}$-class $\mathcal{C} \subseteq \mathrm{Red}(w^{-1})$ with shape $F$ we have $\#\mathcal{C} = \#\mathscr{L}(F)$; this is clear from the existence of a bijection
\[
\begin{array}{rcl}
\mathcal{C} & \to & \mathscr{L}(F) \\
v & \mapsto & \text{$S_{1} \subseteq \cdots \subseteq S_{n-1}$ with $S_{i} = \Omega_{v}([i])$}
\end{array}.
\]
Indeed, by definition, $F_{v}$ must be $\Omega_{v}([i])$-trimmable for each $1 \le i \le n-1$, while any $(S_{1} \subseteq \cdots \subseteq S_{n-1}) \in \mathscr{L}(F)$ determines a word $v \in \mathcal{C}$ by setting $\{v_{j}\} = \Omega_{v'}^{-1}(S_{j} \setminus S_{j-1})$ for any $v' \in \mathcal{C}$.
\end{proof}

\printbibliography

\end{document}